\documentclass[onecolumn,journal]{IEEEtran}
\usepackage{hyperref}
\usepackage{siunitx}
\usepackage{makecell}
\usepackage{easyReview}
\usepackage{amssymb}
\usepackage{amsmath}
\usepackage{amsfonts}
\usepackage{graphicx}
\usepackage{color}
\usepackage{caption}
\usepackage{multirow}
\usepackage{diagbox}
\usepackage{lineno}
\usepackage{subcaption}
\usepackage{mathrsfs}
\usepackage{amscd}
\usepackage{url}
\usepackage{enumitem}
\usepackage{booktabs}
\usepackage{tabularx}
\usepackage{makecell}
\usepackage{bm}
\usepackage{bbm}
\usepackage{stmaryrd}

\graphicspath{{Fig/}}  % 图像可以省略最原始路径，只需要图像名称即可
\usepackage{tikz}
\usetikzlibrary{shadows, positioning, fit, backgrounds, calc, shapes.geometric, arrows.meta}
\usepackage{dashrule}
\usepackage{threeparttable}
\newtheorem{theorem}{Theorem}[section]

\newtheorem{algorithm}{Algorithm}[section]

\newtheorem{defi}{Definition}[section]

\newtheorem{lem}{Lemma}[section]

\newtheorem{remark}{Remark}[section]

\newenvironment{proof}[1][Proof]{\noindent\textbf{#1.} }{\ \hfill\rule{0.3em}{0.5em}}

\usepackage{mathtools}
\newcommand{\G}{\mathcal{G}}

\newcommand{\M}{\mathcal{M}}

\newcommand{\mS}{\mathcal{S}}

\newcommand{\X}{\mathcal{X}}
\newcommand{\Y}{\mathcal{Y}}
\newcommand{\Z}{\mathcal{Z}}

\newcommand{\Tr}{\mathrm{Tr}}

\newcommand{\rank}{\operatorname{rank}}

\usepackage{algorithm}
\usepackage{algpseudocode}
\usepackage[algo2e,ruled,linesnumbered]{algorithm2e}

\ifCLASSINFOpdf
\else
\fi
\begin{document}

%\linenumbers
\title{Macro–Micro Tucker Decomposition with Adaptive Historical Dependencies for Online Traffic Prediction}

%\orcidlink{0000-0002-8051-7477}%\orcidlink{0009-0006-7410-3370}

\author{
	\IEEEauthorblockN{
		\textbf{Quan Yu}\textsuperscript{a,b},
		\textbf{Jie Ni}\textsuperscript{c},
		\textbf{Yu-Hong Dai}\textsuperscript{d,e,*}\thanks{*Corresponding author.},
		\textbf{Xiongjun Zhang}\textsuperscript{a,b}
		\thanks{E-mail address: 
			quanyu@ccnu.edu.cn (Q. Yu),
			jie\_ni2@163.com (J. Ni),
			dyh@lsec.cc.ac.cn (Y.-H. Dai),
			xjzhang@ccnu.edu.cn (X. Zhang)}
	}
	
	\IEEEauthorblockA{
		\textsuperscript{a} School of Mathematics and Statistics, Central China Normal University, Wuhan 430079, China \\
		\textsuperscript{b} Key Laboratory of Nonlinear Analysis and Applications (Ministry of Education), Central China Normal University \\
		\textsuperscript{c} School of Mathematics and Statistics, Beijing Institute of Technology, Beijing 100081, China  \\ 
		\textsuperscript{d} State Key Laboratory of Mathematical Sciences, Academy of Mathematics and Systems Science, Chinese Academy of Sciences, Beijing 100190, China       \\
		\textsuperscript{e} School of Mathematical Sciences, University of Chinese Academy of Sciences, Beijing 100049, China      
	}
}


\markboth{}%Journal of \LaTeX\ Class Files,~Vol.~14, No.~8, August~2015}%
{Shell \MakeLowercase{\textit{et al.}}: Bare Demo of IEEEtran.cls for IEEE Journals}



\maketitle

\begin{abstract}
	Accurate and efficient online traffic prediction is essential for real-time traffic management. Predicting multiple future time points at once is challenging, particularly when a separate temporal state must be estimated for each prediction step. In fixed-lag autoregressive models, this task is further constrained by historical references selected through predefined temporal offsets rather than according to current traffic conditions. To address these challenges, we propose MTAH, a \underline{M}acro--micro \underline{T}ucker decomposition framework with \underline{A}daptive \underline{H}istorical dependencies. MTAH groups consecutive observations into non-overlapping patches and organizes them into a third-order tensor, explicitly representing temporal evolution across patches and traffic variations within each patch. A robust group sparse Tucker model then separates low-rank traffic structure from sparse anomalies and represents each patch by a macroscopic latent state. This representation allows future observations to be reconstructed from predicted patch-level states, reducing the number of latent states to be estimated without changing the physical prediction horizon. To predict these states, a temporal similarity graph is jointly learned to identify historical traffic patterns resembling current conditions, and their subsequent evolution provides adaptive references for prediction. As new observations arrive, a sequential update scheme adapts the model without reoptimizing all historical states. An alternating direction method of multipliers based algorithm with convergence guarantees is developed for optimization. Experiments on four PeMS datasets demonstrate the prediction accuracy and computational efficiency of MTAH. Further evaluations show its robustness to structured missing observations and sparse noise.
\end{abstract}

% \fi
\IEEEpeerreviewmaketitle

\section{Introduction}
\IEEEPARstart{A}{ccurate} online traffic prediction is a core function of intelligent transportation systems, supporting real-time signal control, incident response, and traveler information services~\cite{VKG14,ASYN26}. With high-frequency measurements continuously collected across detector networks, the prediction task is to estimate traffic states for multiple future time steps at each prediction origin~\cite{ZCS25}. Accurate prediction is challenging because traffic conditions are interdependent across connected road locations~\cite{EL18}, while recurrent daily and weekly patterns can be disrupted by incidents and other irregular events~\cite{VKG14,YDC26}. In an online setting, predictors must also incorporate newly available observations to update the model for subsequent predictions, while keeping prediction and update costs computationally affordable as historical data accumulate~\cite{MW11}.

Classical traffic prediction builds on autoregressive (AR) models, which express a future observation as a linear function of a limited number of its own past values \cite{Suz99}; differencing and seasonal terms extend this form to nonstationary and periodic series, giving ARIMA and SARIMA~\cite{NH80,LF99,WH03,KV15}. Such models are simple to estimate and interpret~\cite{SWO02,LBF13}, but each sensor is treated in isolation, 
thereby neglecting correlations among neighboring links and recurring network-wide patterns.  A large family of methods therefore couples AR dynamics with matrix or tensor factorization~\cite{CS22,XLCL23,ZL25}. 
%The underlying idea is to let the AR relation act on a small set of latent factors rather than on raw observations: 
The underlying idea is to characterize temporal dependencies through AR modeling of latent factors extracted from the low-rank tensor representation, rather than applying the AR model directly to the original high-dimensional observations:
because these factors are shared across sensors and repeated over periods, they carry the spatial and periodic structure that a single-sensor model cannot represent, while temporal dependence remains by AR coefficients. The same principle has also been used in broader prediction applications, such as behavioral data of open-source software~\cite{CYW24} and spatiotemporal systems data~\cite{TKU17,JSJZ19,CZWZ25,LSWZ25,WZ26}. Despite these advances, two limitations remain. First, predefined temporal lags restrict the selection of historical references, preventing it from adapting to the current traffic state. Second, temporal evolution is modeled at the level of individual time points, with a separate latent state predicted for each future time step. Prediction becomes increasingly challenging over longer horizons as uncertainty about future traffic conditions grows, while local waveform patterns, such as the rise, peak, and decline of a traffic wave, are not explicitly captured as coherent units.

Deep spatio-temporal networks provide a complementary route. They replace handcrafted lags with learned representations of the traffic series, first through stacked autoencoders that learn hierarchical traffic flow features~\cite{LDK15,ZHX17} and linear-plus-nonlinear networks that capture nonlinear dependencies~\cite{PS17,XJX23}, and then through graph based designs that model spatial dependence explicitly. A graph convolutional network combined with a gated recurrent unit jointly learns spatial and temporal dependence~\cite{LYSL18,ZSZ20}, and attention based spatial-temporal architectures employ self-attention and temporal embeddings to capture dynamic spatial correlations and periodic patterns~\cite{GLF19,ZFW20,GLW22}. Later work enriches this template along several directions: periodic dynamic graphs whose connectivity is inferred from learned periodic features~\cite{FWC25}, decomposition based recurrent graph convolution that separates normal and abnormal traffic signals~\cite{WFW23}, multiscale recurrent networks with fully adaptive spatial-temporal graphs~\cite{LZL26}, adaptive spatial-temporal representation learning~\cite{SZW22,LDJ23,LXZ25}, and Mamba based state-space models that enlarge the effective horizon~\cite{HZL26,XMJ26}. A related line packs consecutive observations into temporal patches or blocks so that local waveforms are processed as units rather than isolated points~\cite{NNSK23}. These networks attain strong prediction accuracy, yet most are trained offline and then kept fixed after deployment, and the few online learners that adapt to streaming measurements pay a high update cost~\cite{WTBRO25}.

In this paper, we propose MTAH, a macro--micro Tucker framework with adaptive historical dependencies for online traffic prediction. Unlike temporal factorization formulations that assign a latent state to each time point~\cite{WZ26}, MTAH represents each temporal patch by a macroscopic state and models within-patch variations through a shared microscopic factor. It therefore predicts multiple future time points by estimating fewer patch-level states and reconstructing the corresponding observations, without changing the physical prediction horizon. Rather than relying on fixed temporal lags~\cite{CS22}, MTAH learns a temporal similarity graph to retrieve historical states resembling the current state and uses their subsequent evolution to guide prediction. For online adaptation, it retains previously estimated historical states and updates new states, the graph, and the remaining Tucker components in separate steps, rather than jointly reoptimizing the expanded historical model. The main contributions are summarized as follows.
\begin{itemize}
	\item We develop a robust group sparse Tucker model for macro--micro traffic representation, with separate temporal modes for evolution across patches and variations within each patch. The model separates low-rank traffic structure from sparse anomalies and enables multi-step prediction through patch-level latent states, reducing the number of states to be predicted without changing the physical prediction horizon.
	\item We couple macroscopic state estimation with temporal similarity graph learning to support adaptive historical selection. The learned graph identifies historical states similar to the current state, and their subsequent state changes are used to fit a weighted local prediction mapping. This mechanism makes historical references depend on current traffic conditions rather than predefined temporal offsets.
	\item We develop a sequential online update scheme that retains historical latent states, estimates and appends states for newly observed patches, and then updates the graph and the remaining Tucker components in separate steps. This scheme avoids joint reoptimization over the expanded history. An ADMM based algorithm with convergence guarantees is developed for the offline learning problem.
\end{itemize}

The remainder of this paper is organized as follows. Section~\ref{Sec:pre} introduces the notation and reviews Tucker decomposition. Section~\ref{Sec:method} presents the MTAH framework, including macro--micro tensor construction, adaptive historical dependency learning, and sequential online updating. Section~\ref{Sec:opt} describes the optimization algorithms. Section~\ref{Sec:exp} reports experimental results on real-world traffic datasets. Finally, Section~\ref{Sec:con} concludes the paper.
%{\color{blue}The proof of the main results are deferred to the supplementary material.}

\section{Notations and Preliminaries}\label{Sec:pre}

\subsection{Basic Notations}
For a positive integer \(n\), let \([n] := \{1,2,\ldots,n\}\).
Scalars, vectors, matrices, and tensors are denoted by \(x\), \(\bm{x}\), \(X\), and \(\mathcal X\), respectively.
$\mathbf{I}_m$ denotes the $m\times m$ identity matrix.
For a third-order tensor \(\mathcal X \in \mathbb{R}^{n_1\times n_2\times n_3}\), its \((i,j,k)\)-th entry is denoted by \(\mathcal X_{ijk}\) or \(\mathcal X(i,j,k)\).
For any \(\mathcal X,~\mathcal Y \in \mathbb{R}^{n_1\times n_2\times n_3}\), the inner product is defined as
\(\langle \mathcal X,\mathcal Y\rangle = \sum_{i=1}^{n_1}\sum_{j=1}^{n_2}\sum_{k=1}^{n_3} \mathcal X_{ijk}\mathcal Y_{ijk}\).
Throughout this paper, the notation \(\|\cdot\|\) denotes the Euclidean norm for vectors and its natural extension, i.e., the Frobenius norm, for matrices and tensors; in particular, \(\|\mathcal X\| = \sqrt{\langle \mathcal X,\mathcal X\rangle}\).
For \(q\in(0,1)\), the \(\ell_q\)-quasi-norm of \(\mathcal X\) is defined as
\(\|\mathcal X\|_q = \big(\sum_{i=1}^{n_1}\sum_{j=1}^{n_2}\sum_{k=1}^{n_3} |\mathcal X_{ijk}|^q\big)^{1/q}\).
For a matrix \(X\), its spectral norm is denoted by \(\|X\|_2\).
The $\ell_{2,0}$-norm of \(X\) is defined as
\(\|X\|_{2,0} = \sum_j \|X_{:,j}\|^0\), which counts the number of nonzero columns of \(X\).
More generally, for \(0<q\le1\), the $\ell_{2,q}$-norm of \(X\) is defined as
\(\|X\|_{2,q} = \big(\sum_j \|X_{:,j}\|^q\big)^{1/q}\).

\subsection{Preliminaries on Tucker Decomposition}

Since all tensors considered in this paper are third-order tensors, we present the following definitions in the third-order setting. More detailed discussions on Tucker decomposition can be found in \cite{KB09}.

\begin{defi}[Mode-\(i\) Unfolding]
	Let \(\mathcal X \in \mathbb{R}^{n_1\times n_2\times n_3}\) be a third-order tensor. For \(i\in[3]\), the mode-\(i\) unfolding of \(\mathcal X\), denoted by \(X_{(i)}\), is the matrix obtained by arranging all mode-\(i\) fibers of \(\mathcal X\) as its columns. In particular, \(X_{(1)}\in\mathbb{R}^{n_1\times n_2n_3}\), \(X_{(2)}\in\mathbb{R}^{n_2\times n_1n_3}\), and \(X_{(3)}\in\mathbb{R}^{n_3\times n_1n_2}\).
\end{defi}

\begin{defi}[Mode-\(i\) Product]
	Let \(\mathcal X \in \mathbb{R}^{n_1\times n_2\times n_3}\) and \(U \in \mathbb{R}^{m\times n_i}\), where \(i\in[3]\). The mode-\(i\) product of \(\mathcal X\) and \(U\), denoted by \(\mathcal X\times_i U\), is defined as a tensor of size \(n_1\times\cdots\times n_{i-1}\times m\times n_{i+1}\times\cdots\times n_3\), whose entries are given by
	\[
	(\mathcal X\times_i U)_{u_1\cdots u_{i-1} j u_{i+1}\cdots u_3}
	=
	\sum_{u_i=1}^{n_i} \X_{u_1\cdots u_i\cdots u_3}U_{j u_i}.
	\]
	Equivalently, its mode-\(i\) unfolding satisfies \((\mathcal X\times_i U)_{(i)} = U X_{(i)}\).
\end{defi}

\begin{defi}[Tucker Decomposition]
	A third-order tensor \(\mathcal X \in \mathbb{R}^{n_1\times n_2\times n_3}\) is said to admit a Tucker decomposition if it can be expressed as
	\[
	\mathcal X=\llbracket \mathcal G;U_1,U_2,U_3\rrbracket
	:=\mathcal G\times_1 U_1\times_2 U_2\times_3 U_3,
	\]
	where \(\mathcal G\in\mathbb{R}^{r_1\times r_2\times r_3}\) is the core tensor, and \(U_1\in\mathbb{R}^{n_1\times r_1}\), \(U_2\in\mathbb{R}^{n_2\times r_2}\), and \(U_3\in\mathbb{R}^{n_3\times r_3}\) are the factor matrices.
\end{defi}

%For later use, 
We recall two equivalent representations of Tucker decomposition. If
$\mathcal X=\llbracket \mathcal G;U_1,U_2,U_3\rrbracket$,
then its mode-\(i\) unfoldings satisfy
\begin{equation*}
\begin{aligned}
	X_{(1)}=U_1 G_{(1)}(U_3\otimes U_2)^\top,\quad
	X_{(2)}=U_2 G_{(2)}(U_3\otimes U_1)^\top,\quad
	X_{(3)}=U_3 G_{(3)}(U_2\otimes U_1)^\top,
\end{aligned}
\end{equation*}
and its vectorized form is given by
\[
\mathrm{vec}(\mathcal X)
=
(U_3\otimes U_2\otimes U_1)\mathrm{vec}(\mathcal G),
\]
where \(\otimes\) denotes the Kronecker product, and \(\mathrm{vec}(\mathcal X)\) denotes the vectorization of \(\mathcal X\), obtained by stacking all its entries into a column vector.

\begin{defi}[Tucker Rank]
	For \(\mathcal X \in \mathbb{R}^{n_1\times n_2\times n_3}\), its Tucker rank is defined as
	\[
	\mathrm{rank}_{\mathrm{tc}}(\mathcal X)
	=
	\bigl(\mathrm{rank}(X_{(1)}),\,\mathrm{rank}(X_{(2)}),\,\mathrm{rank}(X_{(3)})\bigr).
	\]
\end{defi}

\section{MTAH for Online Traffic Prediction}\label{Sec:method}

\subsection{Problem Definition and Motivation}
Consider an online traffic prediction scenario over a road network with $N$ spatial locations. At the current time $t$, the available historical observations are arranged as a matrix $Y_t\in\mathbb{R}^{N\times t}$, where each column records the traffic states across all locations at one time step. Given $Y_t$ and a prediction horizon $h$, the objective is to estimate the future block $\widehat{Y}_{t+1:t+h}\in\mathbb{R}^{N\times h}$. As illustrated in Fig.~\ref{fig:flow}(a), once the observations corresponding to this prediction horizon become available, they are appended to the historical matrix and used to update the model. This rolling prediction procedure advances the current time from $t$ to $t+h$, followed by $t+2h$, and so forth.

Although this point-wise formulation is straightforward, it presents three limitations for online multi-step prediction:
\begin{itemize}
	\item \textbf{Point-level prediction over long horizons.} A horizon of $h$ time steps requires estimating $h$ future temporal states. Prediction becomes more challenging over longer horizons as uncertainty about future traffic conditions increases. Recursive strategies may additionally propagate errors from earlier predictions to later steps.
	\item \textbf{Limited representation of local waveforms.} Organizing observations along a single temporal axis does not explicitly distinguish local waveform structure from temporal evolution over longer periods. Patterns such as the rise, peak, and decline of a traffic wave are therefore not represented as coherent units.
	\item \textbf{Rigid historical dependencies.} Conventional AR formulations use predefined temporal lags to select historical references. These references remain tied to prescribed offsets rather than adapting to the current traffic state, even when more relevant historical conditions occur elsewhere in the available history.
\end{itemize}

\subsection{Macro--Micro Temporal Tensor Construction}
\begin{figure}[!htbp]
	\centering
	\includegraphics[width=0.8\linewidth]{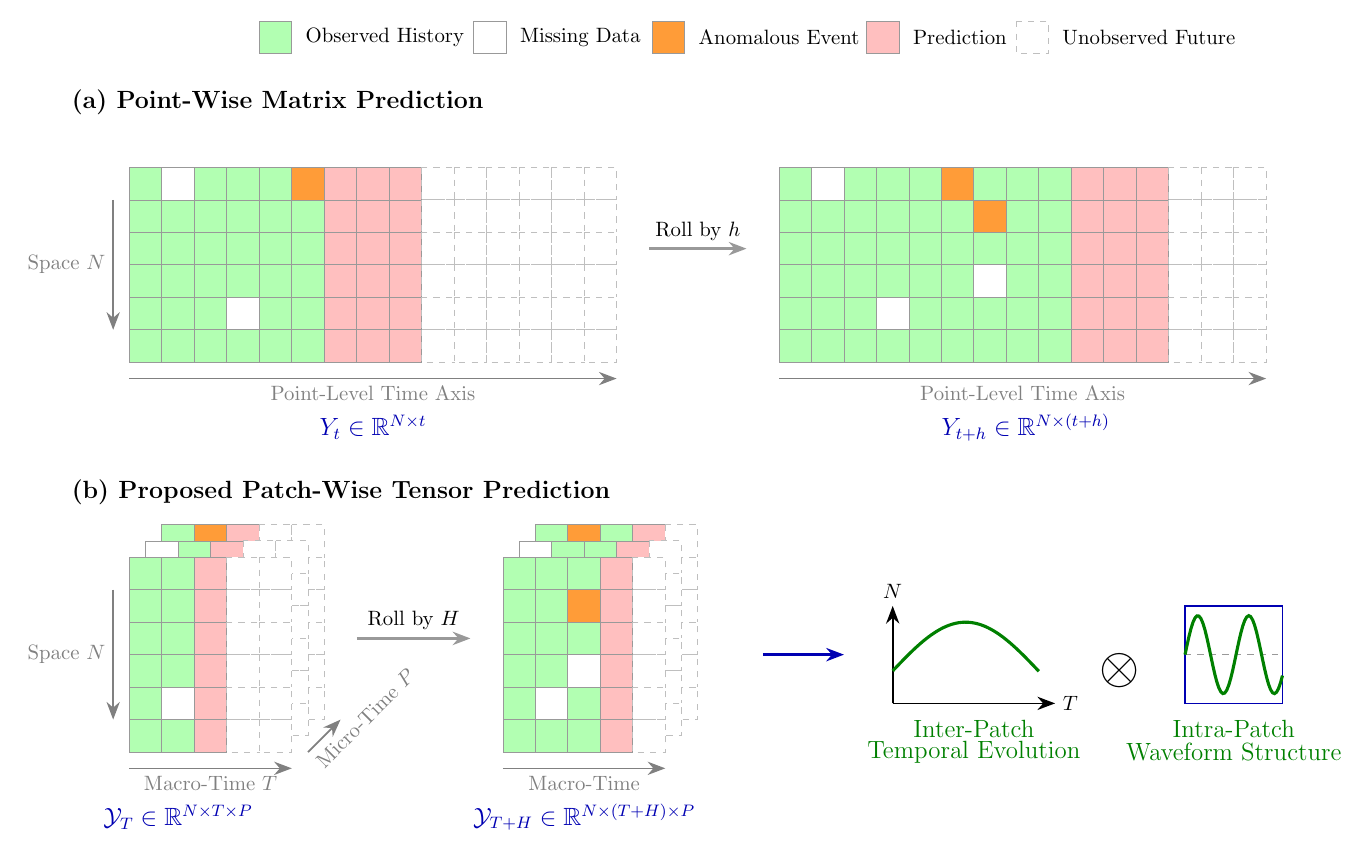}
	\caption{Comparison of the point-wise matrix representation and the proposed macro--micro tensor representation for online traffic prediction.}
	\label{fig:flow}
\end{figure}

To address the first two limitations identified above, we reorganize the traffic matrix into a patch-wise tensor representation. As illustrated in Fig.~\ref{fig:flow}(b), the historical sequence is partitioned into $T$ consecutive, non-overlapping patches of length $P$, where $t=TP$. The resulting third-order tensor $\mathcal{Y}_{T}\in\mathbb{R}^{N\times T\times P}$ is defined by
\[
\mathcal{Y}_{T}(:,\tau,p)
=
Y_t(:,(\tau-1)P+p),
\quad \tau\in[T],\;p\in[P].
\]
For $\mathcal{Y}_{T}$, mode-$1$ indexes the $N$ spatial locations. Mode-$2$ indexes consecutive patches and represents macroscopic temporal evolution across patches, while mode-$3$ indexes positions within each patch and retains microscopic waveform structure. This construction separates the original temporal axis into two complementary modes for macroscopic evolution and local waveform variation.

For a prediction horizon satisfying $h=HP$, the future block is represented by $H$ patches, with $\widehat{\mathcal{Y}}_{T+1:T+H}\in\mathbb{R}^{N\times H\times P}$. Under this representation, the Tucker model introduced below predicts one mode-$2$ latent state per future patch and reconstructs all $h$ future time points using the core tensor and the spatial and microscopic waveform factors. Thus, the number of future temporal states to be estimated is reduced from $h$ point-level states to $H$ patch-level states without changing the physical prediction horizon.

Once the corresponding observations become available, they are arranged into a tensor block and appended along mode-$2$, expanding the historical tensor from $\mathcal{Y}_{T}$ to $\mathcal{Y}_{T+H}$. The prediction origin then advances by $H$ patches. 
Missing entries and sparse anomalies hinder the reliable modeling of spatio-temporal traffic patterns, while continuously arriving data necessitate efficient online model updates.
 These considerations motivate the offline initialization and sequential online updating procedures developed below.

\subsection{Stage I: Offline Initialization}
Stage~I jointly learns a robust Tucker representation of the historical macro--micro tensor $\mathcal{Y}_{T}$ and a temporal similarity graph over its macroscopic latent states. The model accommodates missing observations and separates regular traffic structure from sparse anomalies. The learned states and graph support historical neighbor selection, while the core tensor and the spatial and microscopic waveform factors are used to reconstruct future traffic observations in Stage~II.

\subsubsection{Robust Group Sparse Tucker Decomposition}
Traffic observations may contain both missing entries and anomalies \cite{LZC24,HHZ26,YDC26}. To accommodate these data imperfections, we jointly recover a completed tensor $\mathcal{M}_T$ and decompose it into a regular low-rank traffic component $\mathcal{X}_T$ and a sparse anomaly component $\mathcal{S}_T$ by solving
\begin{equation}\label{model:ls}
	\begin{array}{cl}
		\mathop{\arg\min}\limits_{\mathcal{M}_T,\mathcal{X}_T,\mathcal{S}_T}& \rank_{\mathrm{tc}}(\mathcal{X}_T)+\gamma\|\mathcal{S}_T\|_0 \\
		\mbox{\rm s.t.}& \mathcal{M}_T=\mathcal{X}_T+\mathcal{S}_T,~\mathscr{P}_\Omega(\mathcal{M}_T) = \mathscr{P}_\Omega(\mathcal{Y}_T).
	\end{array}
\end{equation}
Here, $\rank_{\mathrm{tc}}(\mathcal{X}_T)$ denotes the Tucker rank of the regular traffic component, $\gamma>0$ is a given constant, $\mathscr{P}_\Omega(\cdot)$ projects a tensor onto the observed index set $\Omega$, and $\|\mathcal{S}_T\|_0$ counts its nonzero entries. The low-rank component captures the shared structure across the three tensor modes, while $\mathcal{S}_T$ accounts for sparse deviations caused by transient events or corrupted measurements.

We parameterize the low-rank component using Tucker decomposition:
\begin{equation}\label{eq:tucker}
	\mathcal{X}_T = \llbracket \mathcal{G}_T; A_T,B_T,C_T \rrbracket.
\end{equation}
The factor matrices $A_T$, $B_T$, and $C_T$ describe the spatial, macroscopic temporal, and microscopic waveform modes, respectively, while $\mathcal{G}_T$ characterizes their interactions. The following result connects the Tucker rank with column-wise group sparsity in the factor matrices.

\begin{theorem}\label{thm:tucker_l20_rank_relaxed}
	For any tensor $\mathcal{X} \in \mathbb{R}^{n_1 \times n_2 \times n_3}$ and any given integer tuple $(r_1, r_2, r_3)$ satisfying $\rank(X_{(k)}) \le r_k \le n_k$ for $k\in[3]$, the following assertion holds:
	\begin{equation*}
		\sum_{k=1}^3\rank(X_{(k)})
		= \min_{\mathcal{X} = \llbracket \mathcal{G}; A, B, C \rrbracket}
		\big( \|A\|_{2,0} + \|B\|_{2,0} + \|C\|_{2,0} \big),
	\end{equation*}
	where $\mathcal{G} \in \mathbb{R}^{r_1 \times r_2 \times r_3}$, $A \in \mathbb{R}^{n_1 \times r_1}$, $B \in \mathbb{R}^{n_2 \times r_2}$, and $C \in \mathbb{R}^{n_3 \times r_3}$.
\end{theorem}
\begin{proof}
	See Appendix \ref{Appendix:tucker_l20_rank_relaxed} for the proof.
\end{proof}

%Theorem~\ref{thm:tucker_l20_rank_relaxed} shows that the sum of the Tucker ranks equals the minimum of \(\|A\|_{2,0}+\|B\|_{2,0}+\|C\|_{2,0}\) over Tucker factorizations. This identity is used only as modeling motivation, not as an equivalent rewriting of the objective below. In particular, we do not impose an \(\ell_{2,q}\) penalty on the macroscopic factor \(B_T\): its row dimension \(T\) is the number of historical patches and must be retained for neighbor search, so \(B_T\) is kept at the prescribed width \(r_2\) and is regularized by a Frobenius term together with the adaptive Dirichlet energy introduced below. Column-wise \(\ell_{2,q}\) penalties are applied only to \(A_T\) and \(C_T\), which suppress redundant spatial and intra-patch waveform components. We further replace the \(\ell_0\) anomaly penalty by its \(\ell_q\) surrogate and regularize \(\mathcal{G}_T\) by its Frobenius norm to control scaling. This yields the following surrogate model

%Theorem~\ref{thm:tucker_l20_rank_relaxed} motivates Tucker rank control through column group sparsity. 
Theorem~\ref{thm:tucker_l20_rank_relaxed} establishes the connection between Tucker rank control and column group sparsity, motivating the use of group sparsity regularization for low-rank tensor modeling.
Rather than applying it to all factors, we impose continuous $\ell_{2,q}$ penalties on $A_T$ and $C_T$ to suppress redundant spatial and microscopic waveform components. For the macroscopic factor $B_T$, we avoid additional column sparsity to preserve flexibility in representing macroscopic temporal evolution.
We further approximate the $\ell_0$ anomaly penalty with its continuous $\ell_q$ surrogate and regularize $\mathcal{G}_T$ by its Frobenius norm to control scaling. This yields the following surrogate:
\begin{equation}\label{model:gs}
	\begin{array}{cl}
		\mathop{\min}\limits_{\substack{\M_T,\G_T,\mathcal{S}_T,A_T,B_T,C_T}}~
		& \lambda_0\|\G_T\|^2+\lambda_1\|A_T\|_{2,q}^q
		+ \lambda_2\|B_T\|^2 
		+ \lambda_3\|C_T\|_{2,q}^q
		+ \gamma\|\mathcal{S}_T\|_q^q \\
		\mbox{\rm s.t.}
		& \mathcal{M}_T=\llbracket \mathcal{G}_T; A_T,B_T,C_T \rrbracket+\mathcal{S}_T,~
		\mathscr{P}_\Omega(\mathcal{M}_T) = \mathscr{P}_\Omega(\mathcal{Y}_T),
	\end{array}
\end{equation}
where $\lambda_i>0$ are given constants for $i=0,1,2,3$.

\subsubsection{Adaptive Historical Dependency Learning}
The row $B_T(i,:)$ represents the macroscopic latent state of the $i$-th historical patch. To allow historical references to adapt to the current traffic state rather than remain tied to predefined temporal offsets, we introduce a learnable weighted graph over the $T$ historical patches. The graph is learned jointly with the macroscopic states and provides similarity scores for historical neighbor selection during online prediction.

Let $W\in\mathbb{R}^{T\times T}$ be a symmetric nonnegative similarity matrix, and $L=D-W$ be its graph Laplacian, where $D_{ii}=\sum_{j=1}^{T}W_{ij}$. The associated Dirichlet energy is
\[
\Tr\big(B_T^\top L B_T\big)
=
\frac{1}{2}\sum_{i,j=1}^{T}
W_{ij}
\bigl\|B_T(i,:)-B_T(j,:)\bigr\|^2.
\]
For a fixed graph, minimizing this energy encourages macroscopic states connected by larger weights to remain close.

Following~\cite{LSWW22}, we introduce a parameter matrix $K_T\in\mathbb{R}^{T\times T}$ to parameterize the similarity matrix and its graph Laplacian as
\[
\left\{
\begin{array}{l}
	W(K_T)=\dfrac{\exp\big(K_T+K_T^{\top}\big)}{\mathbf{1}_T^{\top}\exp(K_T)\mathbf{1}_T}, \\
	L(K_T)=\big(W(K_T)\cdot\mathbf{1}_{T\times T}\big)\odot\mathbf{I}_T-W(K_T),
\end{array}
\right.
\]
where $\mathbf{1}_T$, $\mathbf{I}_T$, and $\mathbf{1}_{T\times T}$ denote the all-one vector, identity matrix, and all-one matrix, respectively, $\odot$ is the Hadamard product, and $\exp(\cdot)$ is applied elementwise. %This parameterization produces a differentiable symmetric nonnegative graph. With $K_T$ fixed, the Dirichlet term regularizes $B_T$ according to the current graph; with $B_T$ fixed, $K_T$ is updated using the pairwise distances between the recovered macroscopic states. The two variables are thus alternately optimized so that the historical dependencies adapt to the latent traffic states.

Combining the adaptive Dirichlet regularizer with \eqref{model:gs} yields the offline initialization model
\begin{equation}\label{model:Off}
	\begin{array}{cl}
		\mathop{\arg\min}\limits_{\M_T,\G_T,A_T,B_T,C_T,\mathcal{S}_T,K_T}
		& \Tr\big(B_T^{\top}L(K_T)B_T\big)
		+ \lambda_0\|\G_T\|^2
		+ \lambda_1\|A_T\|_{2,q}^q
		+ \lambda_2\|B_T\|^2
		+ \lambda_3\|C_T\|_{2,q}^q
		+ \gamma\|\mathcal{S}_T\|_q^q \\
		\mbox{\rm s.t.}
		& \mathcal{M}_T=\llbracket \G_T; A_T,B_T,C_T \rrbracket+\mathcal{S}_T,~
		\mathscr{P}_\Omega(\mathcal{M}_T) = \mathscr{P}_\Omega(\mathcal{Y}_T).
	\end{array}
\end{equation}

%The resulting $B_T^\star$ and $W_T^\star:=W(K_T^\star)$ are the macroscopic state memory and adaptive dependency graph passed to Stage~II.

The adaptive Dirichlet regularizer links representation learning to the historical selection used for prediction. Rather than imposing smoothness on a prescribed graph, the model jointly learns the macroscopic states and their temporal similarities. The resulting $B_T^\star$ forms the historical state memory, while $W_T^\star:=W(K_T^\star)$ provides the similarity scores used to select historical neighbors in Stage~II. Their subsequent trajectories are then used to predict future patches, allowing historical references to depend on the current traffic state rather than predefined temporal offsets.

\subsection{Stage II: Online Adaptive Prediction}
Stage~II uses the macroscopic states $B_T^\star$ and learned similarities $W_T^\star$ to select historical neighbors and predict the next $H$ patches from their subsequent trajectories. Once the corresponding observations become available, the model is updated sequentially to incorporate the new block and prepare for the next prediction round. This stage consists of prediction from adaptive historical neighbors and sequential online updating.

\subsubsection{Adaptive Historical-Neighbor Prediction}
\begin{figure}[!htbp]
	\centering
	\includegraphics[width=0.8\linewidth]{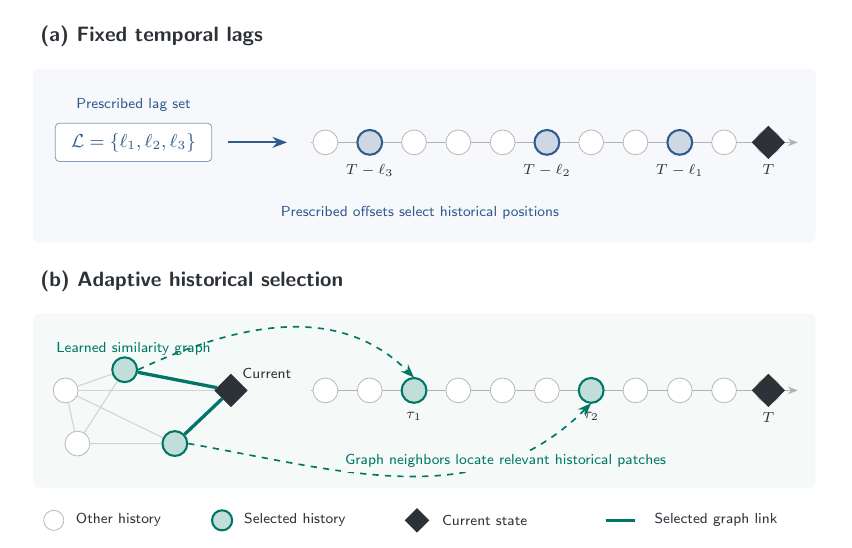}
	\caption{Comparison of historical patch selection based on prescribed temporal offsets and learned state similarities.}
	\label{fig:historical_comparison}
\end{figure}

Let $\bm{b}_\tau$ denote the macroscopic latent state of patch $\tau$, with $B_T^\star(\tau,:)=\bm{b}_\tau^\top$. As illustrated in Fig.~\ref{fig:historical_comparison}, MTAH selects historical neighbors according to learned state similarities rather than predefined temporal offsets. The similarity between the current state $\bm{b}_T$ and a historical state $\bm{b}_\tau$ is measured by $W_T^\star(T,\tau)$. The subsequent evolution of similar historical states provides reference trajectories for predicting changes from the current state.

To use these trajectories, we require each candidate patch $\tau$ to have its subsequent $H$ latent states available in the recovered memory. This gives the admissible index set $\mathcal{I}_T=\{1,\ldots,T-H\}$. From this set, we select the $\kappa$ indices with the highest similarity scores and denote the resulting neighbor set by $\mathcal{N}_{\kappa}=\{\tau_1,\ldots,\tau_{\kappa}\}$. The selected similarities are normalized to obtain the weights used to fit the prediction mapping,
\begin{equation}\label{Online:W}
	\tilde{w}_k = \frac{W_T^\star(T,\tau_k)}{\sum_{j=1}^{\kappa} W_T^\star(T,\tau_j)}.
\end{equation}

For each selected neighbor $\tau_k$, we express its subsequent trajectory as changes relative to the initial state,
\[
\Delta_{\tau_k}
=
\bigl[
\bm{b}_{\tau_k+1}-\bm{b}_{\tau_k},
\ldots,
\bm{b}_{\tau_k+H}-\bm{b}_{\tau_k}
\bigr]
\in\mathbb{R}^{r_2\times H}.
\]
Using the selected neighbors, we fit a local linear prediction mapping represented by a tensor $\mathcal{P}\in\mathbb{R}^{r_2\times H\times r_2}$. Each slice $\mathcal{P}_{:,j,:}$ is interpreted as an $r_2\times r_2$ matrix that predicts the change from an initial state to the state $j$ patches later,
\[
\mathcal{P}_{:,j,:}\bm{b}_{\tau_k}
\approx
\bm{b}_{\tau_k+j}-\bm{b}_{\tau_k},
\quad j\in[H].
\]
The product $\mathcal{P}\times_3\bm{b}_{\tau_k}^\top$ collects the predicted changes and is identified with an $r_2\times H$ matrix by omitting its singleton third dimension. We estimate $\mathcal{P}$ by minimizing the weighted discrepancy between the predicted and recovered historical changes,
\begin{equation}\label{Online:P}
	\mathcal{P}^\star
	=
	\mathop{\arg\min}\limits_{\mathcal{P}}\;
	\sum_{k=1}^{\kappa}
	\tilde{w}_k
	\big\|
	\Delta_{\tau_k}
	-
	\mathcal{P}\times_3\bm{b}_{\tau_k}^{\top}
	\big\|^2
	+
	\mu_1\|\mathcal{P}\|^2
	+
	\mu_2\sum_{j=1}^{H-1}
	\big\|
	\mathcal{P}_{:,j+1,:}
	-
	\mathcal{P}_{:,j,:}
	\big\|^2,
\end{equation}
where $\mu_1>0$ controls the magnitude of $\mathcal{P}$ and $\mu_2>0$ encourages smooth variation between the mappings for adjacent future patches.

Since the fitted mapping predicts changes relative to its input state, the future states are obtained by applying it to $\bm{b}_T$ and adding back the current state,
\[
\hat{\bm{b}}_{T+j}
=
\bm{b}_T+\mathcal{P}^\star_{:,j,:}\bm{b}_T,
\quad j\in [H].
\]
Collecting these future states as rows yields
\begin{equation}\label{Online:B}
	\hat{B}_{T+1:T+H} =  \mathbf{1}_H\bm{b}_T^\top + \big( \mathcal{P}^\star \times_3 \bm{b}_T^\top \big)^\top.
\end{equation}

The future traffic block is then reconstructed using the current core tensor and the spatial and microscopic waveform factors,
\begin{equation}\label{Online:Y}
	\hat{\mathcal{Y}}_{T+1:T+H} = \llbracket \mathcal{G}_T^\star; A_T^\star, \hat{B}_{T+1:T+H}, C_T^\star \rrbracket.
\end{equation}
This reconstruction produces all $h=HP$ future time points from the $H$ predicted macroscopic states.

\iffalse
\begin{remark}
	Extrapolating future trajectories by applying the learned residual predictive operator
	$\mathcal{P}^\star$ to the current latent state $\bm{b}_T$ fundamentally differs from naive historical weighted averaging, such as $\sum_k \tilde{w}_k \bm{b}_{\tau_k+h}$.
	The latter is restricted to convex combinations of past observations and therefore lacks the ability to extrapolate beyond previously observed regimes. Moreover, directly averaging absolute future states ignores potential baseline shifts in the latent temporal space, which may lead to discontinuities at the current boundary $T$. In contrast, the proposed approach explicitly learns a residual transition operator $\mathcal{P}^\star$ that models multi-step temporal increments conditioned on the current state. Applying this operator to the real-time latent state $\bm{b}_T$ naturally aligns the predicted trajectory with the current baseline while allowing for principled extrapolation. Furthermore, the temporal smoothness penalty $ \sum_{j}\|\mathcal{P}(:,j+1,:)-\mathcal{P}(:,j,:)\|^2$ promotes coherent multi-step dynamics and mitigates overfitting to local noise.
\end{remark}
\fi

\subsubsection{Sequential Online Update}
After the observations in $\mathcal{Y}_{T+1:T+H}$ become available, the model incorporates the new block through the following three updates rather than resolving the complete joint problem from scratch.

\begin{itemize}
	\item \textbf{Infer the new macroscopic states.} With $\mathcal{G}_T^\star$, $A_T^\star$, and $C_T^\star$ fixed, the newly observed block is decomposed to estimate its macroscopic states and sparse anomalies. Let $\Omega_{\mathrm{new}}$ denote the index set of its observed entries. The predicted trajectory $\hat{B}_{T+1:T+H}$ is used as an approximate reference:
	\begin{equation}\label{Online:ADMM}
		\begin{array}{cl}
			\mathop{\arg\min}\limits_{\mathcal{M},B,\mathcal{S}}
			& \|B-\hat{B}_{T+1:T+H}\|^2
			+\lambda_2\|B\|^2+\gamma\|\mathcal{S}\|_q^q \\
			\mbox{\rm s.t.}
			& \mathcal{M}
			=
			\llbracket \G_T^\star; A_T^\star,B,C_T^\star\rrbracket+\mathcal{S},~
			\mathscr{P}_{\Omega_{\mathrm{new}}}(\mathcal{M}) = \mathscr{P}_{\Omega_{\mathrm{new}}}(\mathcal{Y}_{T+1:T+H}).
		\end{array}
	\end{equation}
	All variables in \eqref{Online:ADMM} refer only to the newly arrived block. Denote its optimizer by $(\mathcal{M}_{\mathrm{new}}^\star,B_{\mathrm{new}}^\star,\mathcal{S}_{\mathrm{new}}^\star)$, the macroscopic memory is extended as $B_{T+H}^\star=[B_T^\star;B_{\mathrm{new}}^\star]$. The corresponding completed data blocks and anomaly blocks are appended along mode-$2$ to form $\mathcal{M}_{T+H}^\star$ and $\mathcal{S}_{T+H}^\star$.
	
	\item \textbf{Update the adaptive dependency graph.} The graph parameter is re-estimated from the expanded macroscopic state memory by solving
	\begin{equation}\label{Online:K}
		\begin{array}{rcl}
			&\mathop{\arg\min}\limits_{K}& \Tr\big((B_{T+H}^\star)^\top L(K) B_{T+H}^\star\big) \\
			&\mbox{\rm s.t.}& L(K)=\big(W(K)\cdot\mathbf{1}_{(T+H)\times (T+H)}\big)\odot\mathbf{I}_{(T+H)}-W(K),\\
			&&W(K)=\dfrac{\exp\big(K+K^{\top}\big)}{\mathbf{1}_{(T+H)}^{\top}\exp(K)\mathbf{1}_{(T+H)}}.
		\end{array}
	\end{equation}
	The minimizer is denoted by $K_{T+H}^\star$, and $W_{T+H}^\star:=W(K_{T+H}^\star)$ supplies the state-dependent similarities used in the next prediction round.

	\item \textbf{Fine-tune the remaining Tucker components.} With $B_{T+H}^\star$, $\mathcal{M}_{T+H}^\star$, and $\mathcal{S}_{T+H}^\star$ fixed, the core tensor and the spatial and microscopic waveform factors are updated by solving the following optimization problem:
	\begin{equation}\label{Online:GAC}
		\begin{array}{cl}
			\mathop{\arg\min}\limits_{\G,A,C}
			& \lambda_0\|\G\|^2 + \lambda_1\|A\|_{2,q}^q+\lambda_3\|C\|_{2,q}^q \\
			\mbox{\rm s.t.}
			& \mathcal{M}_{T+H}^\star
			=
			\llbracket \G; A,B_{T+H}^\star,C\rrbracket+\mathcal{S}_{T+H}^\star.
		\end{array}
	\end{equation}
	The updated solutions are used as the Tucker representation for the next online cycle.
\end{itemize}

This sequential strategy focuses online inference on the newly arrived patch block, while updating the dependency graph and the remaining Tucker components using the expanded state memory. The model then advances by $H$ patches and repeats the procedure for the next block.

\section{Optimization Algorithms}\label{Sec:opt}

We solve \eqref{model:Off} using an inexact block-coordinate Alternating Direction Method of Multipliers (ADMM) scheme that alternately updates the Tucker variables and the adaptive dependency graph. In Stage~II, these updates are applied sequentially to each newly observed patch block without reoptimizing the full history.

The augmented Lagrangian function of \eqref{model:Off} is given by
\begin{equation}\label{eq:ALM}
	\begin{aligned}
		&\mathscr{L}_\rho(\M_T, \G_T, A_T, B_T, C_T, \mathcal{S}_T, K_T; \mathcal{Z}_T)
		= \Tr\big(B_T^{\top}L(K_T)B_T\big)
		+ \lambda_0\|\G_T\|^2
		+ \lambda_1\|A_T\|_{2,q}^q
		+ \lambda_2\|B_T\|^2
		\\&+ \lambda_3\|C_T\|_{2,q}^q
		+ \gamma\|\mathcal{S}_T\|_q^q 
		+ \big\langle \mathcal{Z}_T, \mathcal{M}_T - \llbracket \G_T; A_T,B_T,C_T \rrbracket
		- \mathcal{S}_T \big\rangle 
		+ \frac{\rho}{2}\big\| \mathcal{M}_T - \llbracket \G_T; A_T,B_T,C_T \rrbracket - \mathcal{S}_T \big\|^2,
	\end{aligned}
\end{equation}
where $\rho>0$ is the penalty parameter and $\mathcal{Z}_T$ is the dual variable associated with the reconstruction constraint. The variables are updated sequentially, with each subproblem using the latest available values of the other variables.

\textbf{Computing $\M_T$.} With other variables fixed, $\mathcal{M}_T^{k+1}$ is updated by solving the following subproblem:
\begin{equation}\label{CP:M}
	\begin{array}{cl}
		\mathop{\arg\min}\limits_{\mathcal{M}_T}&   \frac{\rho^k}{2}\big\| \mathcal{M}_T - \llbracket \G_T^k; A_T^k,B_T^k,C_T^k \rrbracket - \mathcal{S}_T^k + \mathcal{Z}_T^k/\rho^k \big\|^2       \\
		\mbox{\rm s.t.}& \mathscr{P}_\Omega\big(\mathcal{M}_T\big) = \mathscr{P}_\Omega\big(\mathcal{Y}_T\big).
	\end{array}
\end{equation}
The optimal solution to  $\M_T$ in \eqref{CP:M} is given by
\begin{equation}\label{SL:M}
	\mathcal{M}_T^{k+1} = \mathscr{P}_\Omega\big(\mathcal{Y}_T\big) + \mathscr{P}_{\Omega^c}\big( \llbracket \G_T^k; A_T^k,B_T^k,C_T^k \rrbracket + \mathcal{S}_T^k - \mathcal{Z}_T^k/\rho^k \big),
\end{equation}
where $\Omega^c$ denotes the complement of the observed index set.

\textbf{Computing $\G_T$.} With other variables fixed, $\G_T^{k+1}$ is updated by solving the following subproblem:
\begin{equation}\label{CP:G}
	\mathop{\arg\min}\limits_{\G_T}~ \lambda_0\|\mathcal{G}_T\|^2 + \frac{\rho^k}{2}\big\| \mathcal{F}^k - \llbracket \mathcal{G}_T; A_T^k, B_T^k, C_T^k \rrbracket \big\|^2,
\end{equation}
where $\mathcal{F}^k = \mathcal{M}_T^{k+1} - \mathcal{S}_T^k + \mathcal{Z}_T^k / \rho^k$. By setting the derivative of the strongly convex objective in Eq. \eqref{CP:G} to zero and leveraging Kronecker product properties, we obtain the exact closed-form solution as
\begin{equation}\label{SL:G}
	\mathrm{vec}(\mathcal{G}_T^{k+1}) = \big( \frac{2\lambda_0}{\rho^k}\mathbf{I}_{r_1 r_2 r_3} + (C_T^k)^\top C_T^k \otimes (B_T^k)^\top B_T^k \otimes (A_T^k)^\top A_T^k \big)^{-1} \mathrm{vec}\big( \llbracket \mathcal{F}^k; (A_T^k)^\top, (B_T^k)^\top, (C_T^k)^\top \rrbracket \big).
\end{equation}

%\begin{remark}
%	Directly computing the exact inverse in Eq. \eqref{SL:G} entails an intractable computational complexity of $\mathcal{O}(r_1^3 r_2^3 r_3^3)$ due to the high-dimensional Kronecker product. To strictly satisfy the low-latency requirements of online forecasting, we elegantly bypass this bottleneck by leveraging the spectral properties of the Kronecker product. This diagonalization strategy equivalently transforms the massive matrix inversion into lightweight tensor operations in the spectral domain, drastically reducing the overall time complexity to merely $\mathcal{O}\big(\sum_{i=1}^3 r_i^3 + r_1 r_2 r_3 \sum_{i=1}^3 r_i \big)$. Detailed mathematical derivations and implementation steps are provided in Appendix \ref{Appendix:SLG}.
%\end{remark}

\textbf{Computing $A_T$.} With other variables fixed, $A_T^{k+1}$ is updated by solving the following subproblem:
\begin{equation}\label{CP:A}
	\begin{aligned}
		\mathop{\arg\min}\limits_{A_T}~ &\lambda_1\|A_T\|_{2,q}^q + \frac{\rho^k}{2}\big\| \mathcal{F}^k - \llbracket \G_T^{k+1}; A_T,B_T^k,C_T^k \rrbracket\big\|^2\\
		=\mathop{\arg\min}\limits_{A_T}~ &\lambda_1\|A_T\|_{2,q}^q + \frac{\rho^k}{2}\big\| A_T D_A^k - F_{(1)}^k \big\|^2,
	\end{aligned}
\end{equation}
where $ D_A^k = {(\G_T^{k+1})}_{(1)} (C_T^k \otimes B_T^k)^\top $.

Let $\varphi_A(A_T)$ be the smooth quadratic fidelity term in \eqref{CP:A}. Since problem \eqref{CP:A} does not have a closed-form solution due to the coupling of variables in the quadratic term, similarly to \cite{Xu14,YB24}, we linearize $\varphi_A(A_T)$ at the current estimate $A_T^k$ and add a proximal penalty term. The subproblem in \eqref{CP:A} is thus gracefully transformed into
\begin{equation}\label{CP:A_}
	\mathop{\arg\min}\limits_{A_T} ~\lambda_1\|A_T\|_{2,q}^q + \frac{l_A^k}{2} \big\| A_T - \big( A_T^k - \nabla \varphi_A(A_T^k) / l_A^k \big) \big\|^2,
\end{equation}
where $\nabla \varphi_A(A_T^k) = \rho^k (A_T^k D_A^k - F_{(1)}^k)(D_A^k)^\top$, and $l_A^k > \rho^k \|D_A^k\|_2^2$ is a strictly bounded Lipschitz constant to guarantee convergence. 

By \cite[Theorem 4.1]{YB24} and \cite{MS12}, the optimal solution of \eqref{CP:A_} is given by
\begin{equation}\label{SL:A}
	A_T^{k+1}(:,r)= \begin{cases}\operatorname{Prox}_{(\lambda_1/l_A^k)|\cdot|^q}(\tilde{a}_r)\tilde{A}_T(:,r)/\tilde{a}_r, & \text{if}~\tilde{a}_r \neq 0, \\ \bm{0}, & \text{if}~\tilde{a}_r=0,\end{cases}
\end{equation}
where $\tilde{A}_T= A_T^k - \nabla \varphi_A(A_T^k) / l_A^k$, $\tilde{a}_r = \|\tilde{A}_T\big(:,r\big)\|$, and
\begin{equation}\label{eq:proxq}
	\operatorname{Prox}_{\lambda|\cdot|^q}(a)= \begin{cases}0, & \text{if}~|a|<\pi_2, \\ \big\{0, \mathrm{sgn}(a)\pi_1\big\}, & \text{if}~|a|=\pi_2, \\ \mathrm{sgn}(a)\pi_{\star}, & \text{if}~|a|>\pi_2,\end{cases}
\end{equation}
where $\pi_1=(2 \lambda(1-q))^{1/(2-q)}$, $\pi_2=\pi_1+\lambda q \pi_1^{q-1}$, and $\pi_{\star} \in(\pi_1,|a|)$ is the solution of $\pi+\lambda q \pi^{q-1}-|a|=0$ with $\pi>0$.

%\begin{remark}
%	Explicitly constructing the Kronecker product $C_T^k \otimes B_T^k$ in the gradient $\nabla \varphi_A(A_T^k)$ leads to an unacceptable $\mathcal{O}(P L r_2 r_3)$ memory explosion. In our implementation, we ingeniously circumvent this bottleneck by exploiting the mixed-product property of Kronecker products and tensor-times-matrix (TTM) sequences, fundamentally avoiding the materialization of any large-scale dense matrices. The detailed derivation is deferred to Appendix \ref{Appendix:FactorMatrices}.
%\end{remark}

\textbf{Computing $B_T$.} With other variables fixed, $B_T^{k+1}$ is updated by solving the following subproblem:
\begin{equation}\label{CP:B}
	\mathop{\arg\min}\limits_{B_T}~\Tr\big(B_T^\top L(K_T^k) B_T\big) + \lambda_2\|B_T\|^2 + \frac{\rho^k}{2}\big\| B_T D_B^k - F_{(2)}^k \big\|^2,
\end{equation}
where $D_B^k = {(\G_T^{k+1})}_{(2)}(C_T^k \otimes A_T^{k+1})^\top$. 
The first-order optimality condition of \eqref{CP:B} is the Sylvester equation
\begin{equation*}
	2 L(K_T^k) B_T + 2 \lambda_2 B_T + \rho^k B_T D_B^k (D_B^k)^\top = \rho^k F_{(2)}^k (D_B^k)^\top.
\end{equation*}
Consequently, the closed-form solution of $B_T^{k+1}$ can be directly computed using standard linear algebra solvers, such as MATLAB’s \texttt{sylvester}, and is given by
\begin{equation}\label{SL:B}
	B_T^{k+1} = \texttt{sylvester}\big(2 L(K_T^k) + \lambda_2\mathbf{I}_T,  \rho^k D_B^k (D_B^k)^\top + \lambda_2\mathbf{I}_{r_2}, \rho^k F_{(2)}^k (D_B^k)^\top\big).
\end{equation}

\textbf{Computing $C_T$.} With other variables fixed, $C_T^{k+1}$ is updated by solving the following subproblem:
\begin{equation}\label{CP:C}
	\mathop{\arg\min}\limits_{C_T}~ \lambda_3\|C_T\|_{2,q}^q + \frac{\rho^k}{2}\big\| C_T D_C^k - F_{(3)}^k \big\|^2,
\end{equation}
where $D_C^k = {(\G_T^{k+1})}_{(3)}(B_T^{k+1} \otimes A_T^{k+1})^\top$. This subproblem has the same structure as \eqref{CP:A}.
Define $\varphi_C(C_T)=\frac{\rho^k}{2}\|C_TD_C^k-F_{(3)}^k\|^2$, choose $l_C^k>\rho^k\|D_C^k\|_2^2$, and set $\tilde{C}_T=C_T^k-\nabla\varphi_C(C_T^k)/l_C^k$, where $\nabla\varphi_C(C_T^k)=\rho^k(C_T^kD_C^k-F_{(3)}^k)(D_C^k)^\top$. Then
\begin{equation}\label{SL:C}
	C_T^{k+1}(:,r)= \begin{cases}\operatorname{prox}_{(\lambda_3/l_C^k)|\cdot|^q}(\tilde{c}_r)\tilde{C}_T(:,r)/\tilde{c}_r, & \text{if}~\tilde{c}_r>0, \\ \bm{0}, & \text{if}~\tilde{c}_r=0,\end{cases}
\end{equation}
where $\tilde{c}_r=\|\tilde{C}_T(:,r)\|$ and the scalar proximal operator $|\cdot|^q$ is defined in \eqref{eq:proxq}.

\textbf{Computing $\mathcal{S}_T$.} With other variables fixed, $S_T^{k+1}$ is updated by solving the following subproblem:
\begin{equation}\label{CP:S}
	\mathop{\arg\min}\limits_{\mathcal{S}_T}~ \gamma\|\mathcal{S}_T\|_q^q + \frac{\rho^k}{2}\big\| \mathcal{S}_T - \tilde{\mS} \big\|^2,
\end{equation}
where $\tilde{\mS} = \mathcal{M}_T^{k+1} - \llbracket \G_T^{k+1}; A_T^{k+1},B_T^{k+1},C_T^{k+1} \rrbracket + \mathcal{Z}_T^k / \rho^k$. Due to the element-wise separability of 
%Eq. 
model \eqref{CP:S}, its optimal solution is explicitly given by
\begin{equation}\label{SL:S}
	\mathcal{S}_T^{k+1}(n,t,p)=\operatorname{prox}_{(\gamma/\rho^k)|\cdot|^q}\big(\widetilde{\mathcal{S}}(n,t,p)\big).
\end{equation}

\textbf{Computing $K_T$.} With other variables fixed, $K_T^{k+1}$ is updated by solving the following subproblem:
\begin{equation}\label{CP:K}
	\begin{array}{cl}
		\mathop{\arg\min}\limits_{K_T}&     \Tr\big( (B_T^{k+1})^\top L(K_T) B_T^{k+1} \big)     \\
		\mbox{\rm s.t.}& L(K_T)=\big(W(K_T)\cdot\mathbf{1}_{T\times T}\big)\odot\mathbf{I}_T-W(K_T),\\
		&W(K_T)=\dfrac{\exp\big(K_T+K_T^{\top}\big)}{\mathbf{1}_T^{\top}\exp(K_T)\mathbf{1}_T}.
	\end{array}
\end{equation}
Let $\psi(K_T):= \Tr\big( (B_T^{k+1})^\top L(K_T) B_T^{k+1} \big)$.
To avoid the prohibitive cost of exact minimization caused by highly non-linear couplings, $K_T$ is efficiently updated via a single gradient descent step as follows
\begin{equation}\label{SL:K}
	K_T^{k+1} = K_T^k - \eta_K \nabla \psi(K_T^k),
\end{equation}
where $\eta_K > 0$ denotes the learning rate, and
\begin{equation}\label{grad_K}
	\nabla \psi(K_T^k) = W(K_T^k) \odot E^k - \frac{\psi(K_T^k)}{\mathbf{1}_T^\top \exp(K_T^k) \mathbf{1}_T} \exp(K_T^k).
\end{equation}
Here, the matrix $E^k$ is defined elementwise as $E^k(i,j) =\|B_T^{k+1}(i,:)-B_T^{k+1}(j,:)\|^2$.

Building upon the derived update rules, we present the complete ADMM framework for offline initialization, which is summarized in Algorithm~\ref{Alg:offline}.

\begin{algorithm}[!htbp]
	\caption{Stage I: Offline Initialization Using ADMM.}\label{Alg:offline}
	\KwIn{Incomplete tensor $\Y_T$, regularization parameters $\gamma$ and $\{\lambda_i\}_{i=0}^3$, and initialization $k \leftarrow 0$.}
	
	Update $\M_T^{k+1}$ via \eqref{SL:M}; \label{Alg:offline-step1}
	
	Update $\G_T^{k+1}$ via \eqref{SL:G};
	
	Update $A_T^{k+1}$ via \eqref{SL:A};
	
	Update $B_T^{k+1}$ via \eqref{SL:B};
	
	Update $C_T^{k+1}$ via \eqref{SL:C};
	
	Update $\mS_T^{k+1}$ via \eqref{SL:S};
	
	Update $K_T^{k+1}$ via \eqref{SL:K};
	
	Update Lagrangian multipliers and penalty parameters via
	\begin{equation}\label{SL:Lag}
		\left\{\begin{array}{l}
			\mathcal{Z}_T^{k+1} = \mathcal{Z}_T^k + \rho^k \big( \mathcal{M}_T^{k+1} - \llbracket \G_T^{k+1}; A_T^{k+1}, B_T^{k+1}, C_T^{k+1} \rrbracket - \mathcal{S}_T^{k+1} \big);\\
			\rho^{k+1} = \eta_{\rho} \rho^k.
		\end{array}\right.
	\end{equation}
	
	If a termination criterion is met, set $ \M_T^{\star} := \M_T^{k+1} $, $ \G_T^{\star} := \G_T^{k+1} $, $A_T^{\star} := A_T^{k+1}$, $B_T^{\star}:=B_T^{k+1}$, $ C_T^{\star}:= C_T^{k+1}$, $ \mS_T^{\star}:= \mS_T^{k+1}$, $K_T^{\star}:=K_T^{k+1}$; else, set $k\leftarrow k+1$, return to Step \ref{Alg:offline-step1};
	
	\KwOut{$\G_T^{\star}$, $A_T^{\star}$, $B_T^{\star}$, $C_T^{\star}$, and $K_T^{\star}$.}
\end{algorithm}

\begin{remark}(Computational Complexity Analysis)
	For an input tensor of size $N\times T\times P$, assume the standard low-rank setting $r_1\ll N$, $r_2\ll T$, and $r_3\ll P$, and let $r=\max\{r_1,r_2,r_3\}$. The Tucker contractions and reconstructions involved in the primal-block updates then cost $\mathcal{O}(NTPr)$ per iteration. Computing the pairwise distances between the rows of $B_T$ and updating the dense dependency graph cost $\mathcal{O}(T^2r_2)$. The $B_T$ update in \eqref{SL:B} solves a $T\times r_2$ Sylvester equation, requiring $\mathcal{O}(T^3+r_2^3)$ operations with a dense solver. Directly solving the core system in \eqref{SL:G} costs $\mathcal{O}((r_1r_2r_3)^3)$, whereas exploiting its Kronecker structure reduces the rank-dependent cost to $\mathcal{O}(\sum_{i=1}^3r_i^3+r_1r_2r_3\sum_{i=1}^3r_i)$. Therefore, the dominant per-iteration complexity of the structured offline solver is $\mathcal{O}\left(NTPr+T^2r_2+T^3+\sum_{i=1}^3r_i^3+r_1r_2r_3\sum_{i=1}^3r_i\right)$.
\end{remark}

%While the offline ADMM framework in Algorithm~\ref{Alg:offline} provides a reliable reference solution, repeatedly solving the full-history optimization problem is impractical for real-time forecasting as the observation window grows. To this end, Stage~II transitions the offline optimization into an online adaptive scheme. Rather than discarding historical latent structures, the spatial and waveform dictionaries and the core tensor are retained as structural priors to avoid redundant global recomputations. Upon the arrival of new streaming observations, the online computation follows a decoupled design: the macroscopic temporal state and the associated sparse residual are iteratively inferred using only the newly observed data block, whereas the temporal similarity matrix and the remaining components $(\mathcal{G}, A, C)$ are updated in a single step based on the aggregated historical representation. The complete online adaptive procedure is summarized in Algorithm~\ref{Alg:online}.

Repeatedly solving the full-history problem becomes increasingly expensive as new observations accumulate. Algorithm~\ref{Alg:online} therefore retains the offline representation and alternates between adaptive historical-neighbor prediction and blockwise model updating.

\begin{algorithm}[!htbp]
	\caption{Stage II: Online Adaptive Prediction}\label{Alg:online}
	\KwIn{Core tensor $\mathcal{G}_T^\star$, spatial dictionary $A_T^\star$, waveform dictionary $C_T^\star$, macroscopic temporal memory $B_T^\star$, and temporal similarity matrix $W_T^\star$.}
	
	\tcp{Phase 1: Adaptive historical-neighbor prediction}
	Identify the top-$\kappa$ historical neighbors $\mathcal{N}_{\kappa}$ and compute  $\tilde{w}_k$ via \eqref{Online:W};
	
	Learn $\mathcal{P}^\star$ via \eqref{Online:P};
	
	Extrapolate $\hat{B}_{T+1:T+H}$ via \eqref{Online:B};
	
	Reconstruct $\hat{\mathcal{Y}}_{T+1:T+H}$ via \eqref{Online:Y};
	
	If the prediction horizon is reached, terminate; otherwise, proceed to the next step;
	
	\tcp{Phase 2: Sequential online update}
	Update $B_{T+1:T+H}^\star$ and $\mathcal{S}_{T+1:T+H}^\star$ by solving \eqref{Online:ADMM} via ADMM, using $\hat{B}_{T+1:T+H}$ as a proximal anchor;
	
	Update $K_{T+H}^\star$ via \eqref{Online:K};
	
	Sequentially fine-tune $\mathcal{G}_{T+H}^\star$, $A_{T+H}^\star$, and $C_{T+H}^\star$ via \eqref{SL:G}, \eqref{SL:A}, and \eqref{SL:C};
	
	Update the global time index $T \leftarrow T+H$;
	
	\KwOut{Predicted streams $\hat{\mathcal{Y}}_{T+1:T+H}$, $\hat{\mathcal{Y}}_{T+H+1:T+2H}$, \ldots.}
	
\end{algorithm}

The following theorem states the convergence guarantee for the offline solver.
\begin{theorem}\label{Thm:CA}
	Let $\{\hat{\Theta}_T^k\}_{k=1}^{\infty}:= \{\mathcal{M}_T^k, \G_T^k, A_T^k, B_T^k, C_T^k, \mathcal{S}_T^k, K_T^k; \Z_T^k\}_{k=1}^{\infty}$ be the sequence generated by Algorithm \ref{Alg:offline}. Then, any accumulation point of $\{\hat{\Theta}_T^k\}_{k=1}^{\infty}$ is a Karush-Kuhn-Tucker (KKT) point of the optimization problem \eqref{model:Off}.
\end{theorem}
\begin{proof}
	See Appendix \ref{Appendix:CA} for the proof.
\end{proof}

\section{Numerical Experiments}\label{Sec:exp}
This section evaluates MTAH on two real-world traffic datasets. We examine its prediction accuracy, computational efficiency, robustness to structured missing observations, and sensitivity to the main hyperparameters. All experiments are conducted in MATLAB R2025b on a workstation with an Intel Core i5-12500H CPU (2.50 GHz) and 16 GB RAM.

All competing methods are implemented using the default parameter settings recommended in their original papers or publicly available implementations. For MTAH, the Tucker rank is set to $(\lceil N/2 \rceil, \lceil T/2 \rceil,2)$. The exponent in the sparse component regularizer $\|\mathcal{S}_T\|_q^q$ is set to $0.9$, whereas that in the column group sparsity regularizers $\|A_T\|_{2,q}^q$ and $\|C_T\|_{2,q}^q$ is set to $0.1$. The ADMM penalty parameter is initialized as $\rho^0=0.5$ and increased by a factor of $\eta_{\rho}=1.5$ at each iteration, while the step size for updating the dependency graph is set to $\eta_K=0.1$. The remaining regularization parameters are set to $\lambda_0=0.1$, $\lambda_1=0.1$, $\lambda_2=1$, $\lambda_3=1$, and $\gamma=10^{-2}$. For online prediction, we use $\kappa=10$, $\mu_1=5\times10^{-4}$, and $\mu_2=10^{-4}$. Unless otherwise specified, these settings are used throughout all experiments. 
The offline optimization is terminated when the following criterion is satisfied for five consecutive iterations: 
\begin{equation*} 
	\text{Err}:=\max\{ \|\G_T^{k+1} - \G_T^k\|\infty,~\|A_T^{k+1} - A_T^k\|\infty, \|B_T^{k+1} - B_T^k\|\infty,~\|C_T^{k+1} - C_T^k\|\infty \}  < 10^{-2}. 
\end{equation*} 
The maximum number of iterations is set to 50.

\subsection{Experimental Setup}
We use four datasets from the Caltrans Performance Measurement System (PeMS)\footnote{\url{https://pems.dot.ca.gov/}}: PeMSD3, PeMSD4, PeMSD7, and PeMSD8. We evaluate traffic volume prediction on all four datasets and additionally evaluate occupancy and speed prediction on PeMSD4 and PeMSD8. The observations are sampled at 5-minute intervals, yielding 288 observations per sensor per day. To use the same spatial dimension across all four datasets, we retain all 170 sensors in PeMSD8 and select 170 sensors from each of PeMSD3, PeMSD4, and PeMSD7.

For each dataset, we use 15 days of historical observations for offline initialization and the subsequent 5 days for online prediction. Unless otherwise stated, comparisons are conducted under full observations with a 2-hour prediction horizon, corresponding to 24 future time steps at each prediction origin.
We compare MTAH with seven representative methods covering dynamical systems, low-rank factorization, and deep spatiotemporal learning: 
\begin{itemize}
	\item \textbf{circDMDsp}~\cite{WS23}: This is a dynamical system based method that combines dynamic mode decomposition with an anti-circulant structure. It further uses sparsity promotion to retain the dominant dynamic modes and suppress redundant components.
	\item \textbf{BTMF}~\cite{CS22}: This is a Bayesian temporal matrix factorization method that couples low-rank matrix factorization with a vector AR process. It captures spatial correlations through latent factors and models temporal evolution using predefined AR lags.
	\item \textbf{HTMF}~\cite{CZC25}: This is a low-rank matrix factorization method with a Hankel temporal structure. The Hankel embedding organizes delayed observations into a structured matrix to represent nonstationary and long-range temporal patterns.
	\item \textbf{PDG2Seq}~\cite{FWC25}: This is a sequence-to-sequence traffic prediction method that combines periodic feature selection with dynamic graph construction. It captures recurring temporal patterns and time-varying spatial correlations.
	\item \textbf{DDGCRN}~\cite{WFW23}: This is a dynamic graph convolutional recurrent model that first decomposes traffic signals into components with different temporal characteristics. A dynamically generated graph is then used to describe evolving spatial dependencies.
	\item \textbf{DOL}~\cite{WTBRO25}: This is a distribution-aware online learning framework developed for streaming traffic data. It combines streaming memory with location-specific learners to update the prediction model as the underlying traffic distribution evolves.
	\item \textbf{AmTGBiM}~\cite{XMJ26}: This is a long-term traffic prediction model that combines an adaptive masked spatial transformer, dynamic graph attention, and Mamba blocks. These modules jointly model spatial interactions and long-range temporal dependencies.
\end{itemize}

Prediction accuracy is evaluated using the root mean square error (RMSE) and mean absolute percentage error (MAPE):
\begin{equation*}
	\mathrm{RMSE}=\sqrt{\frac{1}{n_{\mathrm{eval}}}\sum_{i=1}^{n_{\mathrm{eval}}}(x_i-\hat{x}_i)^2},\quad\mathrm{MAPE}=\frac{100\%}{n_{\mathrm{eval}}}\sum_{i=1}^{n_{\mathrm{eval}}}\left|\frac{x_i-\hat{x}_i}{x_i}\right|,
\end{equation*}
where $x_i$ and $\hat{x}_i$ are the true and predicted traffic values, respectively, and $n_{\mathrm{eval}}$ is the number of evaluated entries. Lower values indicate better prediction performance.

\subsection{Experimental Results}

Tables~\ref{tab:accuracy_all} and~\ref{tab:time_all} jointly compare prediction accuracy and computational cost under full observations with a 2-hour prediction horizon. MTAH achieves the lowest prediction errors across all evaluated datasets and variables, except for MAPE in occupancy on PeMSD4 and speed on PeMSD4 and PeMSD8, where it remains close to the best results, with gaps of 0.74, 0.14, and 0.20 percentage points, respectively. The matrix factorization methods BTMF and HTMF obtain competitive errors in several cases, but neither consistently matches MTAH across the three traffic variables. This behavior may be partly explained by their temporal reference structures: BTMF relies on predefined AR lags, and HTMF organizes fixed delayed observations into a Hankel structure, so neither reselects historical references according to the current traffic state. The deep spatio-temporal models PDG2Seq and DDGCRN also fail to provide a consistent accuracy advantage, despite their substantially longer training times. AmTGBiM is generally competitive in prediction  error, but its training and inference costs remain much higher than those of MTAH. DOL slightly outperforms MTAH in MAPE for occupancy on PeMSD4 and for speed on both PeMSD4 and PeMSD8. This behavior is consistent with DOL's distribution-aware online learning design, which combines streaming memory with location-specific learners to adapt to evolving local traffic distributions and can therefore control relative errors effectively for some variables. However, DOL does not achieve uniformly better MAPE or RMSE, and its advantage in relative error is accompanied by a substantial computational cost.

Across both datasets and all three traffic variables, MTAH requires only 12.03--14.90~s in total, with training and inference taking roughly 6--8~s and 5--7~s, respectively. This efficiency mainly comes from representing time at the patch level and updating new states, the graph, and other components in separate steps rather than jointly reoptimizing the full history. circDMDsp has the shortest inference time, but its training stage is longer than that of MTAH and its prediction errors are substantially larger. BTMF and HTMF require tens to hundreds of seconds, mainly because of their more expensive matrix factorization procedures. PDG2Seq and DDGCRN incur training times of several thousand seconds, while AmTGBiM requires hundreds of seconds and also has relatively long inference times. DOL is the most computationally demanding baseline: its total running time ranges from 7,648.30 to 15,006.90~s on PeMSD4 and from 9,930.60 to 13,645.30~s on PeMSD8. This cost is high in both stages, with training taking several thousand to more than ten thousand seconds and inference requiring approximately 1,100--1,700~s. Therefore, DOL can provide competitive MAPE for selected traffic variables, but this benefit requires a considerable sacrifice in training and online prediction efficiency. Overall, MTAH provides a more favorable balance between prediction accuracy and computational efficiency by maintaining consistently low RMSE and competitive MAPE while keeping both offline training and online prediction computationally lightweight.

\begin{table*}[!htbp]
	\centering
	\caption{Comparison of prediction accuracy under full observations with a 2-hour prediction horizon.}
	\label{tab:accuracy_all}
	\begin{tabular}{llccccccccc}
		\toprule
		Dataset & Variable & Metric & MTAH & circDMDsp & BTMF & HTMF & PDG2Seq & DDGCRN & DOL & AmTGBiM \\
		\midrule
		\multirow{2}{*}{PeMSD3}
		& \multirow{2}{*}{Volume}
		& RMSE & \textbf{22.52} & 40.90 & 30.53 & 30.12 & 33.16 & 25.78 & 27.58 & 26.73 \\
		& & MAPE & \textbf{16.57} & 38.51 & 22.86 & 28.48 & 31.67 & 22.51 & 19.24 & 20.11 \\
		\midrule
		\multirow{7.25}{*}{PeMSD4}
		& \multirow{2}{*}{Volume}
		& RMSE & \textbf{38.07} & 59.37 & 47.60 & 44.20 & 55.18 & 44.54 & 45.90 & 44.66 \\
		& & MAPE & \textbf{17.41} & 30.40 & 23.90 & 25.49 & 28.25 & 22.12 & 19.28 & 19.89 \\
		\cmidrule(lr){2-11}
		& \multirow{2}{*}{Occupancy}
		& RMSE$^{*}$ & \textbf{2.63} & 3.51 & 2.93 & 2.89 & 3.36 & 2.84 & 2.77 & 2.80 \\
		& & MAPE & 23.59 & 46.35 & 38.91 & 47.91 & 33.32 & 24.15 & \textbf{22.85} & 26.47 \\
		\cmidrule(lr){2-11}
		& \multirow{2}{*}{Speed}
		& RMSE & \textbf{5.07} & 8.10 & 5.74 & 6.01 & 6.36 & 5.74 & 5.42 & 5.31 \\
		& & MAPE & 6.19 & 10.29 & 7.63 & 7.96 & 6.95 & 6.79 & \textbf{6.05} & 6.26 \\
		\midrule
		\multirow{2}{*}{PeMSD7}
		& \multirow{2}{*}{Volume}
		& RMSE & \textbf{38.08} & 62.98 & 52.31 & 57.37 & 55.85 & 49.96 & 47.70 & 46.83 \\
		& & MAPE & \textbf{12.40} & 24.75 & 16.06 & 24.41 & 16.96 & 16.80 & 14.13 & 17.00 \\
		\midrule
		\multirow{7.25}{*}{PeMSD8}
		& \multirow{2}{*}{Volume}
		& RMSE & \textbf{33.61} & 50.80 & 43.90 & 43.40 & 51.43 & 38.02 & 37.33 & 36.66 \\
		& & MAPE & \textbf{12.26} & 21.63 & 16.90 & 17.06 & 24.66 & 15.52 & 13.52 & 14.22 \\
		\cmidrule(lr){2-11}
		& \multirow{2}{*}{Occupancy}
		& RMSE$^{*}$ & \textbf{2.19} & 2.66 & 2.42 & 2.40 & 2.46 & 2.22 & 2.20 & 2.40 \\
		& & MAPE & \textbf{14.56} & 26.84 & 21.74 & 24.11 & 25.58 & 17.45 & 14.87 & 17.59 \\
		\cmidrule(lr){2-11}
		& \multirow{2}{*}{Speed}
		& RMSE & \textbf{3.95} & 5.82 & 4.71 & 4.52 & 4.39 & 4.06 & 3.99 & 4.08 \\
		& & MAPE & 4.02 & 6.10 & 4.98 & 5.05 & 4.19 & 4.07 & \textbf{3.82} & 4.05 \\
		\bottomrule
	\end{tabular}
	\begin{tablenotes}
		\footnotesize
		\item *The RMSE values for occupancy are multiplied by 100.
	\end{tablenotes}
\end{table*}

\begin{table*}[!htbp]
	\centering
	\caption{Comparison of training, inference, and total running times (in seconds) under full observations with a 2-hour prediction horizon.}
	\label{tab:time_all}
	\begin{tabular}{llccccccccc}
		\toprule
		Dataset & Method & \multicolumn{3}{c}{Volume} & \multicolumn{3}{c}{Occupancy} & \multicolumn{3}{c}{Speed} \\
		\cmidrule(lr){3-5} \cmidrule(lr){6-8} \cmidrule(lr){9-11}
		& & Training & Inference & Total & Training & Inference & Total & Training & Inference & Total \\
		\midrule
		\multirow{8}{*}{PeMSD4}
		& MTAH     & 7.81     & 6.10    & 13.92    & 6.70     & 5.90    & 12.60    & 8.01     & 6.54    & 14.55    \\
		& circDMDsp & 34.75    & 0.08    & 34.83    & 51.98    & 0.12    & 52.10    & 40.09    & 0.16    & 40.25    \\
		& BTMF      & 187.63   & 4.27    & 191.90   & 179.35   & 4.29    & 183.64   & 189.12   & 4.35    & 193.47   \\
		& HTMF      & 89.60    & 16.20   & 105.80   & 90.86    & 16.57   & 107.43   & 88.53    & 16.55   & 105.08   \\
		& PDG2Seq   & 2431.90  & 12.56   & 2444.46  & 2427.50  & 12.56   & 2440.06  & 2811.50  & 11.66   & 2823.16  \\
		& DDGCRN    & 3428.40  & 9.25    & 3437.65  & 3425.20  & 9.21    & 3434.41  & 3003.70  & 8.49    & 3012.19  \\
		& DOL       & 13295.00 & 1711.90 & 15006.90 & 12009.00 & 1710.40 & 13719.40 & 5941.40  & 1706.90 & 7648.30  \\
		& AmTGBiM   & 468.29   & 88.11   & 556.40   & 440.74   & 85.82   & 526.56   & 509.93   & 78.51   & 588.44   \\
		\midrule
		\multirow{8}{*}{PeMSD8}
		& MTAH     & 7.30     & 6.00    & 13.30    & 6.32     & 5.71    & 12.03    & 8.03     & 6.86    & 14.90    \\
		& circDMDsp & 37.24    & 0.10    & 37.34    & 50.74    & 0.12    & 50.85    & 42.22    & 0.15    & 42.37    \\
		& BTMF      & 198.79   & 4.70    & 203.49   & 185.04   & 4.18    & 189.22   & 185.29   & 4.21    & 189.50   \\
		& HTMF      & 96.98    & 16.89   & 113.87   & 88.87    & 15.95   & 104.81   & 88.89    & 16.68   & 105.57   \\
		& PDG2Seq   & 4451.10  & 14.44   & 4465.54  & 4462.40  & 13.87   & 4476.27  & 5176.70  & 14.89   & 5191.59  \\
		& DDGCRN    & 3994.20  & 9.25    & 4003.45  & 5631.60  & 9.28    & 5640.88  & 2855.20  & 10.50   & 2865.70  \\
		& DOL       & 10699.00 & 1125.70 & 11824.70 & 12530.00 & 1115.30 & 13645.30 & 8582.50  & 1348.10 & 9930.60  \\
		& AmTGBiM   & 356.82   & 76.68   & 433.50   & 179.10   & 89.54   & 268.64   & 482.91   & 94.48   & 577.39   \\
		\bottomrule
	\end{tabular}
\end{table*}

\begin{figure*}[!htbp]
	\centering
	\begin{subfigure}[b]{1\linewidth}
		\includegraphics[width=\linewidth]{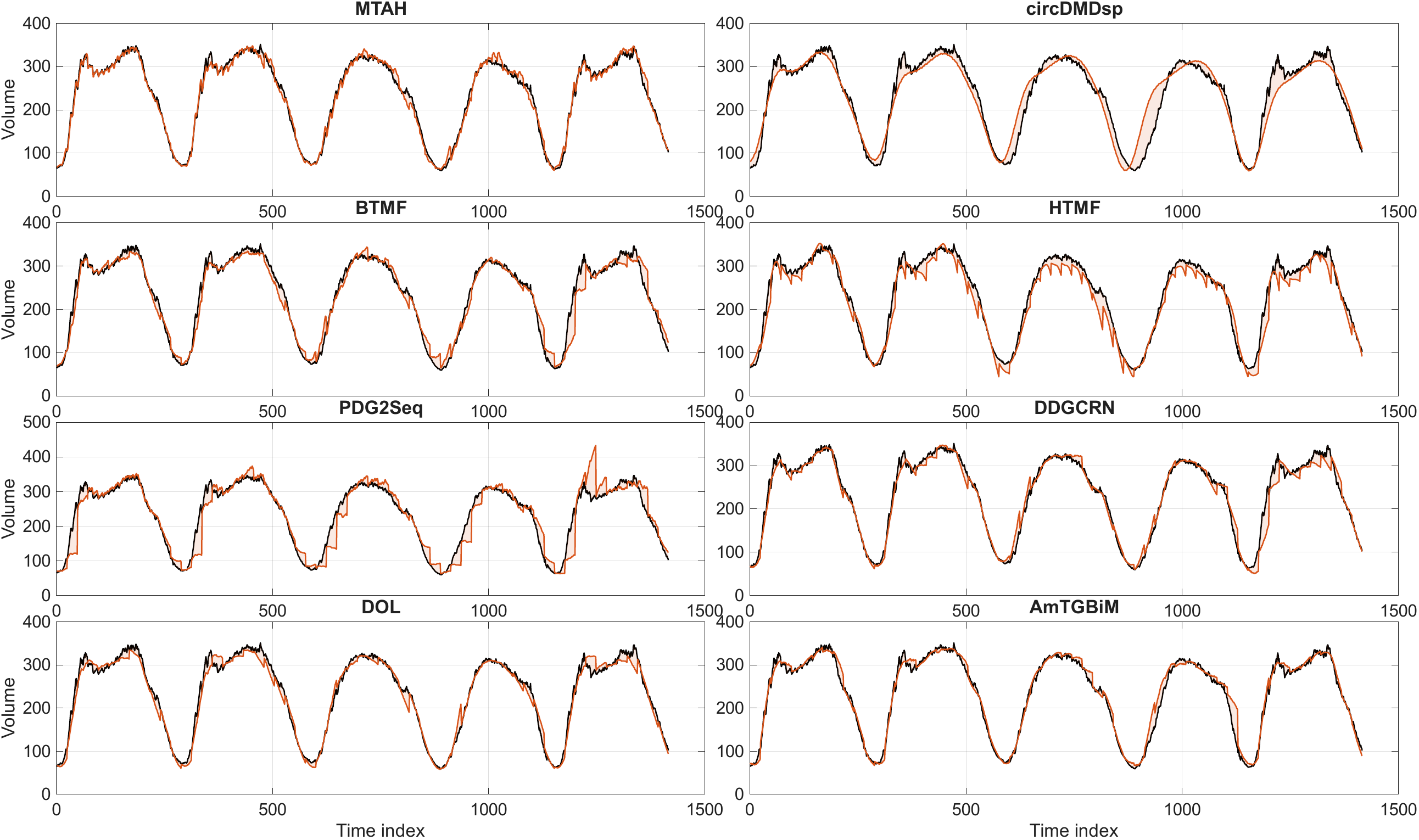}
	\end{subfigure}
	\vfill
	\caption{Time series prediction of average traffic volume on the PeMSD8 dataset under full observations with a 2-hour prediction horizon. In each panel, the black curve is the observed series and the orange curve is the prediction.}
	\label{fig:volume_vs}
\end{figure*}

Fig.~\ref{fig:volume_vs} compares the observed and predicted average traffic volume on PeMSD8, with each curve averaged over all sensors. All methods recover the daily rise and fall of the average traffic volume, but they differ in local variability and in how they track the transitions between nighttime lows and daytime peaks. MTAH remains closest to the observed trajectory. It follows both the nighttime troughs and most daytime peaks, with only a small overall bias, and its larger residuals appear mainly during the evening decay. circDMDsp produces the most oversmoothed predictions. The coarse daily cycle is retained, but short-term fluctuations are largely suppressed and the morning and evening ramps are flattened. BTMF substantially underpredicts the early-morning volume on the fifth day. HTMF shows a persistent negative bias. PDG2Seq exhibits large overshoots that push some predicted peaks well above the observed range, together with substantial errors during the early-morning ramp. The main discrepancies of DDGCRN and AmTGBiM appear on the fifth and fourth days, respectively. DOL tends to understate several daytime peaks. These visual differences are consistent with the lower volume RMSE and MAPE of MTAH in Table~\ref{tab:accuracy_all}.

We next examine the effect of the prediction horizon on traffic prediction using PeMSD7. Table~\ref{tab:pemsd7_horizon_accuracy} compares horizons of $h=20$, $24$, and $30$ time steps, corresponding to 100, 120, and 150 minutes, respectively. MTAH achieves the lowest RMSE and MAPE at all three horizons. As the horizon increases from 20 to 30 steps, its RMSE rises from 36.58 to 39.59 and its MAPE from 12.12\% to 12.75\%, indicating a gradual loss of accuracy when predicting further ahead without new observations. Several competing methods show more pronounced increases in error, particularly HTMF and PDG2Seq. These results show that MTAH maintains its predictive advantage across the tested horizons rather than only at the default 2-hour setting.

\begin{table*}[!htbp]
	\centering
	\caption{Comparison of prediction accuracy on the PeMSD7 dataset under different prediction horizons.}
	\label{tab:pemsd7_horizon_accuracy}
	\begin{tabular}{lcccccc}
		\toprule
		\multirow{2}{*}{Method} & \multicolumn{2}{c}{$h=20$} & \multicolumn{2}{c}{$h=24$} & \multicolumn{2}{c}{$h=30$} \\
		\cmidrule(lr){2-3} \cmidrule(lr){4-5} \cmidrule(lr){6-7}
		& RMSE & MAPE & RMSE & MAPE & RMSE & MAPE \\
		\midrule
		MTAH      & \textbf{36.58} & \textbf{12.12} & \textbf{38.08} & \textbf{12.40} & \textbf{39.59} & \textbf{12.75} \\
		circDMDsp & 62.98 & 24.83 & 62.98 & 24.75 & 62.94 & 24.54 \\
		BTMF      & 49.03 & 15.31 & 52.31 & 16.06 & 55.08 & 16.69 \\
		HTMF      & 52.89 & 22.83 & 57.37 & 24.41 & 74.35 & 30.24 \\
		PDG2Seq   & 50.41 & 15.94 & 55.85 & 16.96 & 61.21 & 19.61 \\
		DDGCRN    & 47.90 & 15.40 & 49.96 & 16.80 & 52.58 & 17.00 \\
		DOL       & 44.28 & 13.72 & 47.70 & 14.13 & 49.47 & 14.93 \\
		AmTGBiM   & 46.67 & 16.72 & 46.83 & 17.00 & 50.77 & 15.78 \\
		\bottomrule
	\end{tabular}
\end{table*}

\begin{figure}[!htbp]
	\centering
	\begin{subfigure}[b]{1\linewidth}
		\includegraphics[width=\linewidth]{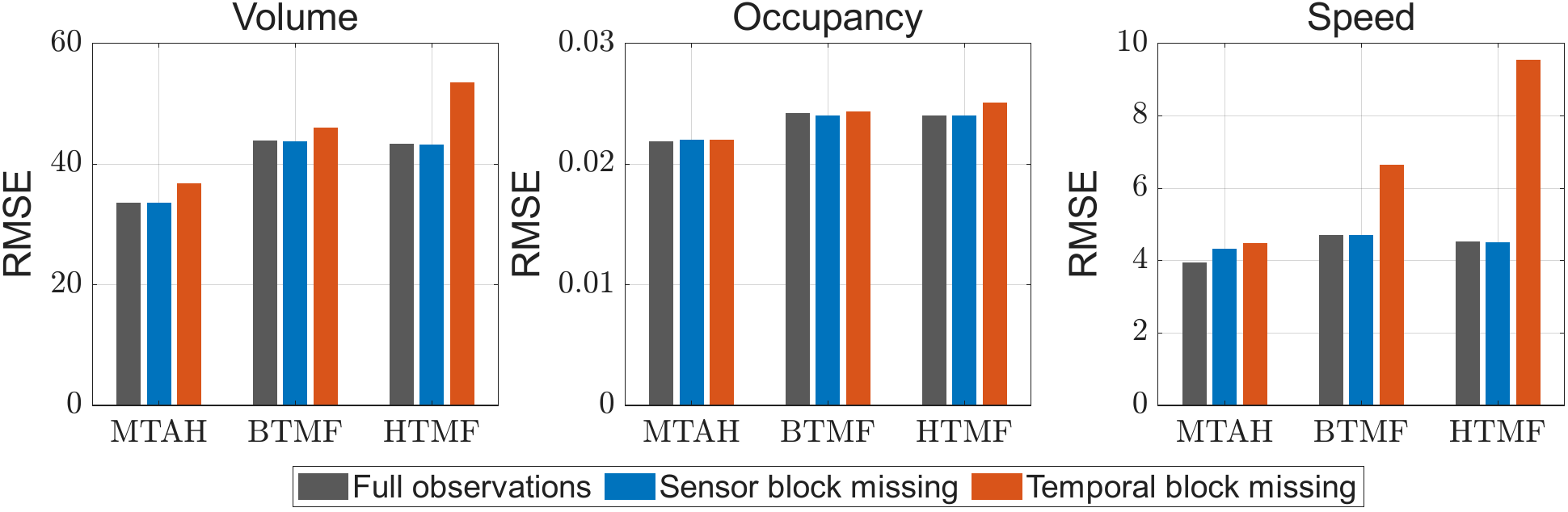}
		\includegraphics[width=\linewidth]{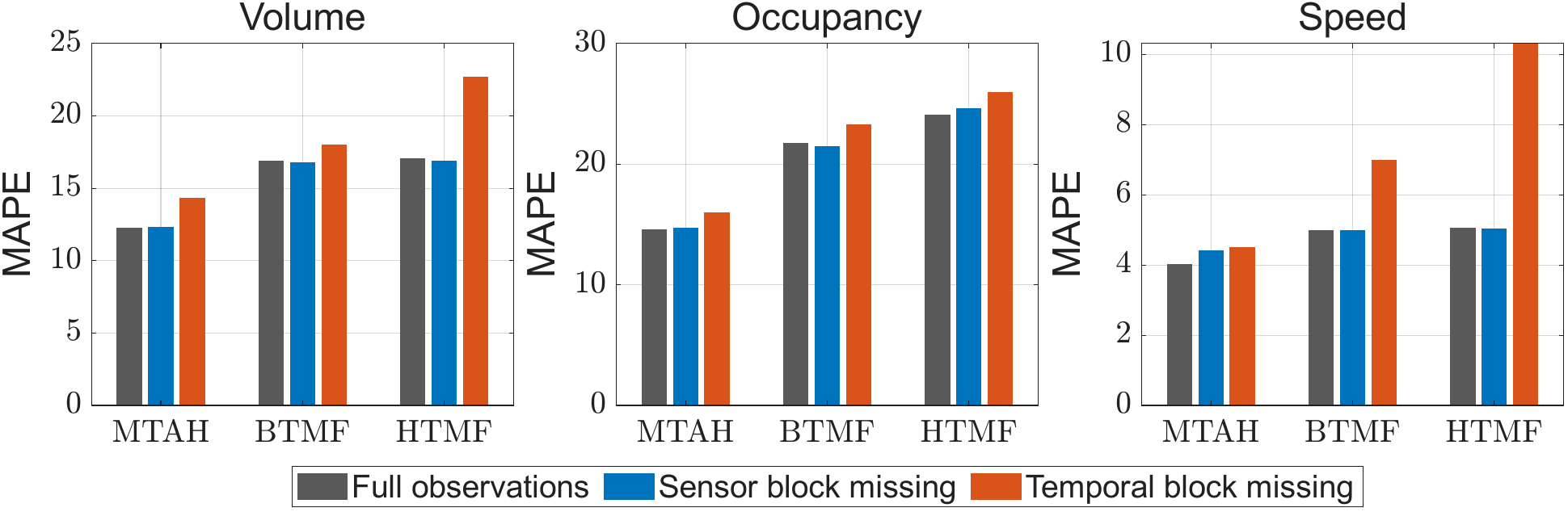}
	\end{subfigure}
	\vfill
	\caption{Comparison of prediction accuracy on the PeMSD8 dataset under different missingness scenarios.}
	\label{fig:Miss}
\end{figure}

We further evaluate the prediction methods under two structured missingness scenarios. In the sensor block missing scenario, 20\% of the sensors are randomly selected, and four continuous 4-hour segments are independently masked for each selected sensor, while the remaining sensors continue to provide observations. This scenario simulates localized and asynchronous sensor failures. In the temporal block missing scenario, four 4-hour intervals are randomly selected and masked across all sensors, simulating network-wide communication or data-collection interruptions. As shown in Fig.~\ref{fig:Miss}, sensor block missing has only a limited effect: the errors of all three methods remain close to those obtained under full observations. This suggests that observations from the remaining sensors provide useful spatial information for compensating for localized data gaps. Temporal block missing is more damaging, because no contemporaneous observations are available during the affected intervals. The deterioration is most pronounced for HTMF in volume and speed, and BTMF also shows a clear increase in speed errors. In all three scenarios, MTAH attains the lowest RMSE and MAPE for volume, occupancy, and speed. Its robustness is most evident for speed under temporal block missing, where the errors of BTMF and HTMF rise substantially while those of MTAH increase only moderately.

Finally, we evaluate robustness to sparse additive spike noise on PeMSD7 by perturbing 10\%, 20\%, or 30\% of the sensor--time entries by $\pm a\sigma_n$, where $a\in\{1,3\}$ and $\sigma_n$ is the standard deviation of the clean training observations from sensor $n$. As shown in Table~\ref{tab:noise}, MTAH achieves the lowest RMSE and MAPE under all tested settings. Its prediction errors remain close to the noise-free results, whereas several competing methods exhibit substantially larger increases, particularly under stronger perturbations. Even at the highest noise level, MTAH retains a clear advantage over the competing methods. These results support the robustness of MTAH to sparse spike corruption in traffic observations.

\begin{table*}[!htbp]
	\centering
	\caption{Comparison of prediction accuracy on the PeMSD7 dataset under different noise levels.}
	\label{tab:noise}
	\begin{tabular}{ccccccccccc}
		\toprule
		Spike amplitude & Corruption rate & Metric & MTAH & circDMDsp & BTMF & HTMF & PDG2Seq & DDGCRN & DOL & AmTGBiM \\
		\midrule
		\multirow{6}{*}{1}
		& \multirow{2}{*}{10\%}
		& RMSE & \textbf{38.47} & 68.68 & 57.14 & 57.98 & 61.94 & 52.53 & 49.33 & 47.86 \\
		& & MAPE & \textbf{12.85} & 28.37 & 18.22 & 24.68 & 18.46 & 18.03 & 15.35 & 18.37 \\
		\cmidrule(lr){2-11}
		& \multirow{2}{*}{20\%}
		& RMSE & \textbf{38.83} & 70.92 & 61.10 & 61.13 & 61.82 & 53.72 & 51.21 & 49.40 \\
		& & MAPE & \textbf{12.71} & 33.03 & 18.83 & 24.72 & 18.59 & 18.62 & 16.11 & 19.68 \\
		\cmidrule(lr){2-11}
		& \multirow{2}{*}{30\%}
		& RMSE & \textbf{39.79} & 76.73 & 63.61 & 62.24 & 62.90 & 54.31 & 51.25 & 51.70 \\
		& & MAPE & \textbf{12.89} & 37.15 & 19.89 & 23.88 & 18.74 & 19.30 & 16.87 & 17.68 \\
		\midrule
		\multirow{6}{*}{3}
		& \multirow{2}{*}{10\%}
		& RMSE & \textbf{39.40} & 82.38 & 69.04 & 65.10 & 61.82 & 56.63 & 49.46 & 47.99 \\
		& & MAPE & \textbf{12.82} & 41.49 & 20.84 & 23.92 & 18.80 & 19.95 & 15.59 & 17.29 \\
		\cmidrule(lr){2-11}
		& \multirow{2}{*}{20\%}
		& RMSE & \textbf{40.40} & 94.75 & 71.18 & 76.91 & 67.33 & 58.42 & 53.86 & 46.90 \\
		& & MAPE & \textbf{13.37} & 51.53 & 21.86 & 27.31 & 19.49 & 20.58 & 16.54 & 16.56 \\
		\cmidrule(lr){2-11}
		& \multirow{2}{*}{30\%}
		& RMSE & \textbf{41.62} & 100.44 & 73.84 & 101.59 & 70.24 & 61.09 & 53.30 & 47.44 \\
		& & MAPE & \textbf{13.64} & 52.69 & 24.42 & 33.99 & 20.55 & 21.37 & 18.24 & 16.43 \\
		\bottomrule
	\end{tabular}
\end{table*}

\subsection{Discussion}
\subsubsection{Parameter Sensitivity}
\begin{figure}[htbp]
	\centering
	\begin{subfigure}[b]{1\linewidth}
		\begin{subfigure}[b]{0.333\linewidth}
			\centering
			\includegraphics[width=\linewidth]{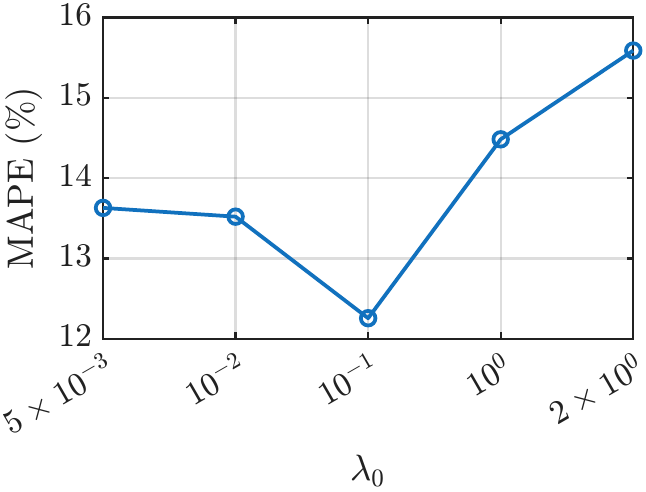}
		\end{subfigure}\hfill   	
		\begin{subfigure}[b]{0.333\linewidth}
			\centering
			\includegraphics[width=\linewidth]{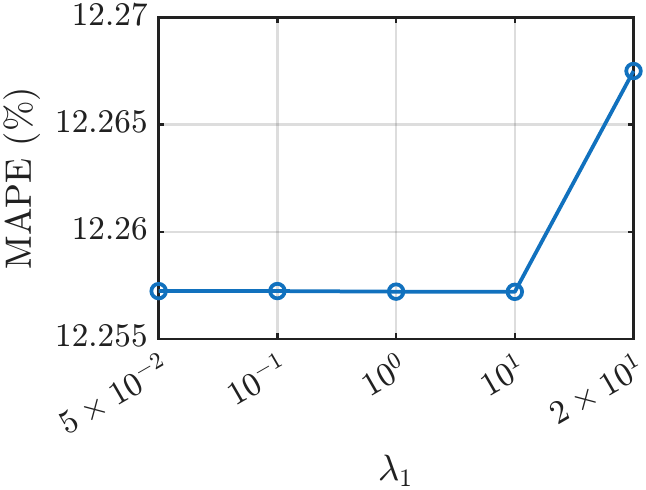}
		\end{subfigure}\hfill 
		\begin{subfigure}[b]{0.333\linewidth}
			\centering
			\includegraphics[width=\linewidth]{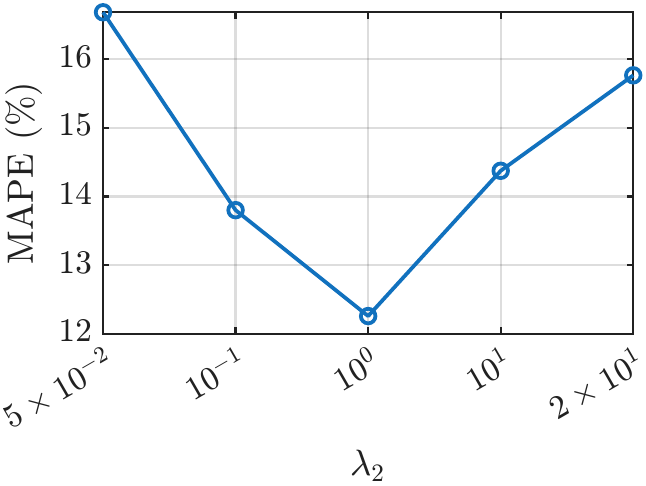}
		\end{subfigure}
		\begin{subfigure}[b]{0.333\linewidth}
			\centering
			\includegraphics[width=\linewidth]{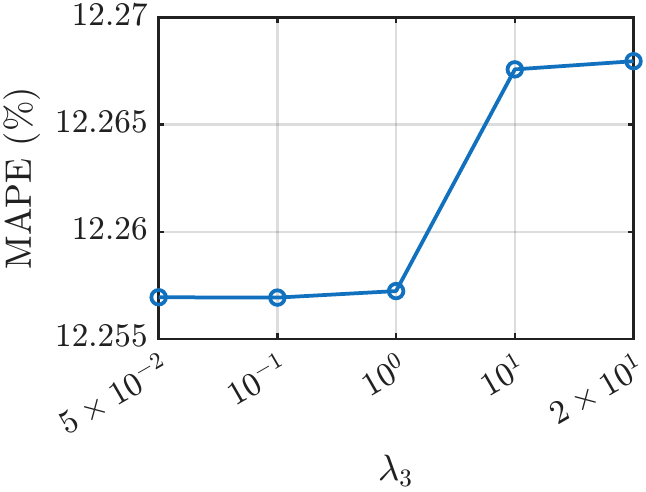}
		\end{subfigure}
		\begin{subfigure}[b]{0.333\linewidth}
			\centering
			\includegraphics[width=\linewidth]{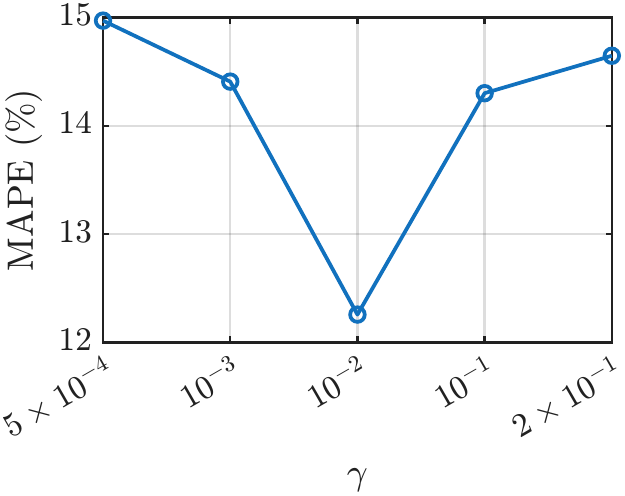}
		\end{subfigure}
	\end{subfigure}
	\vfill
	\caption{Sensitivity analysis with respect to the regularization parameters $\lambda_0$, $\lambda_1$, $\lambda_2$, $\lambda_3$, and $\gamma$.}
	\label{fig:CA_reg}
\end{figure}

We evaluate the sensitivity of MTAH to the regularization parameters $\lambda_0$, $\lambda_1$, $\lambda_2$, $\lambda_3$, and $\gamma$ on PeMSD8 traffic volume under full observations. As shown in Fig.~\ref{fig:CA_reg}, $\lambda_0$, $\lambda_2$, and $\gamma$ exhibit clear intermediate regions of low error. The MAPE decreases as the parameter $\lambda_0$ ($\lambda_2$ or $\gamma$) increases from a small value and rises again when the parameter $\lambda_0$ ($\lambda_2$ or $\gamma$) becomes excessively large. In contrast, the MAPE remains relatively stable over the lower tested ranges of $\lambda_1$ and $\lambda_3$, but increases when these parameters become too large. Accordingly, we set $\lambda_0=0.1$, $\lambda_1=0.1$, $\lambda_2=1$, $\lambda_3=1$, and $\gamma=10^{-2}$, which correspond to regions of low error or relatively stable performance in Fig.~\ref{fig:CA_reg}, for all reported experiments.

\iffalse
As shown in Fig.~\ref{fig:CA_rank}, the sensitivity analysis with respect to the Tucker rank vector $(r_1,r_2,r_3)$ exhibits a non-monotonic trend. As $r_1$, $r_2$, and $r_3$ increase from small values, the prediction error decreases, indicating improved representation capability of the low-rank tensor model. However, further increasing the ranks leads to performance degradation, suggesting that excessively large ranks introduce redundant components and weaken the generalization capability. Based on Fig.~\ref{fig:CA_rank}, we set $r_1=60$, $r_2=30$, and $r_3=5$ in the following experiments.
\begin{figure}[htbp]
	\centering
	\begin{subfigure}[b]{1\linewidth}
		\begin{subfigure}[b]{0.333\linewidth}
			\centering
			\includegraphics[width=\linewidth]{Fig/MTAH_rank_R1_MAPE}
		\end{subfigure}\hfill   	
		\begin{subfigure}[b]{0.333\linewidth}
			\centering
			\includegraphics[width=\linewidth]{Fig/MTAH_rank_R2_MAPE}
		\end{subfigure}\hfill 
		\begin{subfigure}[b]{0.333\linewidth}
			\centering
			\includegraphics[width=\linewidth]{Fig/MTAH_rank_R3_MAPE}
		\end{subfigure}
	\end{subfigure}
	\vfill
	\caption{Sensitivity analysis with respect to the Tucker ranks $r_1$, $r_2$, and $r_3$.}
	\label{fig:CA_rank}
\end{figure}
\fi

\iffalse
As shown in Fig.~\ref{fig:CA_online}, $\kappa$ has a relatively stronger influence on the prediction performance, indicating the importance of historical neighbor selection in the online prediction stage. For $\mu_1$ and $\mu_2$, favorable results are obtained when both parameters are smaller than $10^{-3}$. Based on Fig.~\ref{fig:CA_online}, we set $\kappa=10$, $\mu_1=5\times 10^{-4}$, and $\mu_2=10^{-4}$ in the following experiments.

\begin{figure}[htbp]
	\centering
	\begin{subfigure}[b]{1\linewidth}
		\begin{subfigure}[b]{0.333\linewidth}
			\centering
			\includegraphics[width=\linewidth]{Fig/MTAH_online_kappa_MAPE}
		\end{subfigure}\hfill   	
		\begin{subfigure}[b]{0.333\linewidth}
			\centering
			\includegraphics[width=\linewidth]{Fig/MTAH_online_mu1_MAPE}
		\end{subfigure}\hfill 
		\begin{subfigure}[b]{0.333\linewidth}
			\centering
			\includegraphics[width=\linewidth]{Fig/MTAH_online_mu2_MAPE}
		\end{subfigure}
	\end{subfigure}
	\vfill
	\caption{Sensitivity analysis with respect to the online prediction parameters $\kappa$, $\mu_1$, and $\mu_2$.}
	\label{fig:CA_online}
\end{figure}
\fi

\subsubsection{Ablation Study}
We conduct an ablation study on the PeMSD8 traffic volume data under full observations to quantify the contributions of the macro--micro tensor construction and the adaptive historical dependencies. As shown in Table~\ref{tab:ablation}, removing the macro--micro tensor construction leads to a moderate increase in prediction error: RMSE rises from 33.61 to 35.25, and MAPE increases from 12.26\% to 13.63\%. The computational cost, however, increases substantially, with the total running time rising from 13.30 to 189.42~s. This increase is attributable to the enlarged temporal dimension of the matrix formulation. Specifically, the temporal factor changes from a $360\times 30$ patch-level representation to a $4320\times 30$ point-level representation, while the dense historical-dependency matrix expands from $360\times 360$ to $4320\times 4320$. The resulting Sylvester update and the repeated pairwise-distance, graph-normalization, and Laplacian computations therefore operate on a much larger temporal axis.
Removing the adaptive historical dependencies produces a substantially larger degradation in prediction accuracy. RMSE and MAPE increase to 52.46 and 20.89\%, respectively, whereas the total running time changes only moderately, from 13.30 to 15.07~s. Taken together, these results demonstrate that both the macro--micro tensor construction and the adaptive historical dependencies are essential components of MTAH, since removing either component leads to a clear degradation in the overall prediction performance.

\begin{table*}[t]
	\centering
	\caption{Ablation results for MTAH on the PeMSD8 traffic volume data}.
	\label{tab:ablation}
	\begin{tabular}{lccccc}
		\toprule
		Variant & RMSE & MAPE (\%) & Training (s) & Inference (s) & Total (s) \\
		\midrule
		MTAH & \textbf{33.61} & \textbf{12.26} & 7.30 & 6.00 & \textbf{13.30} \\
		MTAH without macro--micro construction & 35.25 & 13.63 & 129.60 & 59.83 & 189.42 \\
		MTAH without adaptive historical dependencies & 52.46 & 20.89 & 8.25 & 6.82 & 15.07 \\
		\bottomrule
	\end{tabular}
\end{table*}

\subsubsection{Analysis of Adaptive Historical Dependencies}
\begin{figure}
	\centering
	\includegraphics[width=0.8\linewidth]{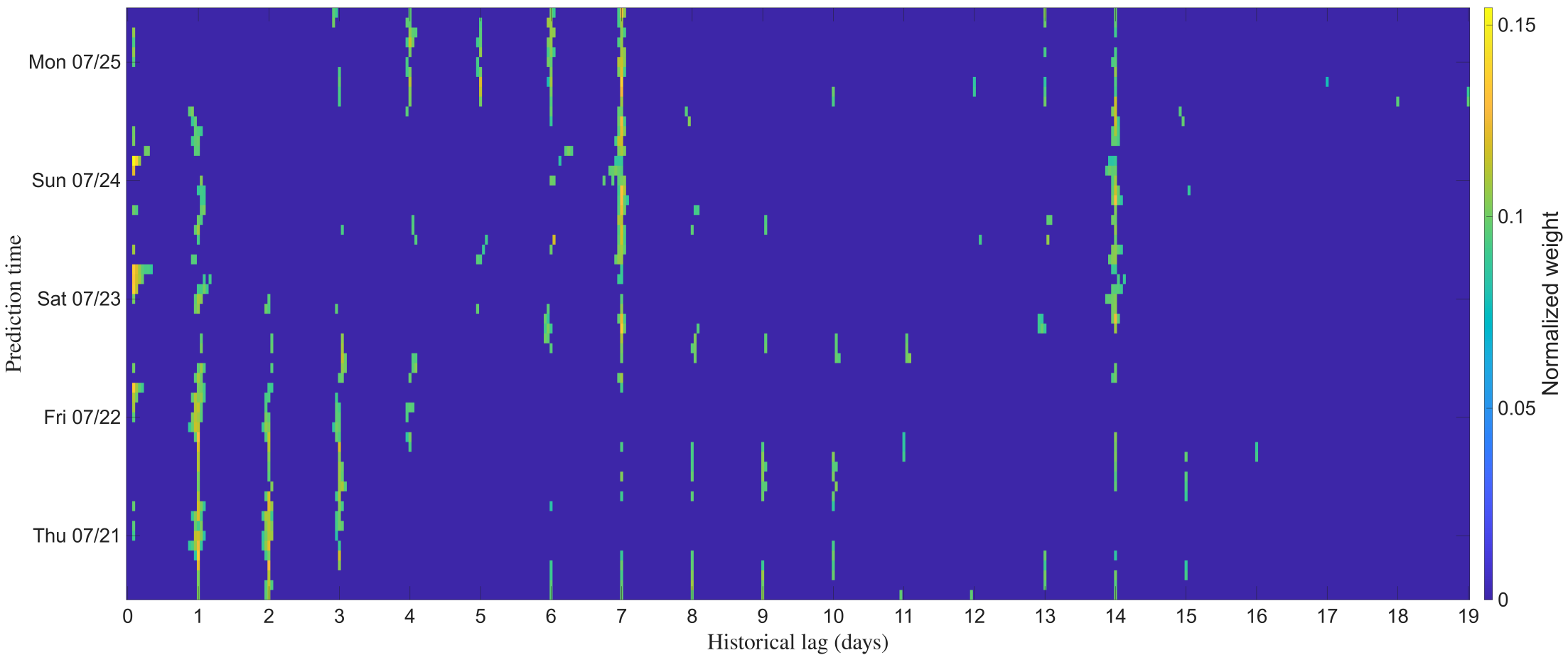}
	\caption{Historical retrieval weights on PeMSD8 traffic volume data. The horizontal axis shows historical lags relative to the current prediction time, expressed in days rather than calendar dates, and the vertical axis shows prediction times.}
	\label{fig:historyretrievalheatmap}
\end{figure}

Fig.~\ref{fig:historyretrievalheatmap} visualizes how MTAH distributes retrieval weights over historical patches at different prediction times. The weight distribution exhibits both daily and weekly recurrence, with greater emphasis on historical periods near daily offsets and corresponding periods in preceding weeks. Such patterns are consistent with the recurrence of traffic conditions at similar times of day and across weekly cycles. However, the distribution is not confined to a fixed set of periodic positions. The locations receiving greater weight vary across prediction times, indicating that the model adjusts its historical references rather than repeatedly selecting the same temporal offsets. Beyond periodic recurrence, the locations receiving greater weight also shift around periodic reference times, suggesting that the retrieved traffic patterns need not align exactly in clock time. At some prediction times, greater weight is assigned to recent patches, indicating a shift in emphasis from periodic references to recent traffic evolution. The weights are also distributed across multiple historical patches, allowing several successor trajectories to inform the prediction model. Taken together, these patterns illustrate a historical selection mechanism that combines periodic recurrence with adaptation to the current traffic state, rather than relying on prescribed temporal offsets. This interpretation complements the ablation results on the contribution of adaptive historical dependencies to prediction accuracy.

\section{Conclusions}\label{Sec:con}
This paper proposed MTAH for online traffic prediction. Consecutive observations were organized into a macro--micro tensor, historical neighbors were selected according to the current macroscopic state, and each newly arrived patch block was absorbed by a sequential update. The resulting predictor reduced the number of future temporal states from the point level to the patch level without changing the physical horizon, captured historical dependence from similar traffic states rather than from a fixed lag structure, and updated only each newly arrived block instead of reoptimizing the full history. Experiments on four PeMS datasets demonstrated the prediction accuracy and computational efficiency of MTAH. Ablation results indicated that the macro--micro construction mainly reduced computational cost, whereas adaptive historical dependencies were essential for prediction accuracy. \\

\noindent\textbf{CRediT authorship contribution statement}\\

\textbf{Quan Yu:} Writing – review \& editing, Writing – original draft, Project administration, Methodology, Investigation, Formal analysis, Data curation, Conceptualization. 
\textbf{Jie Ni:} Writing – review \& editing, Writing – original draft, Methodology, Investigation, Funding acquisition, Formal analysis, Data curation, Conceptualization.
\textbf{Yu-Hong Dai:} Writing – review \& editing, Writing – original draft, Methodology, Investigation, Funding acquisition, Formal analysis, Data curation, Conceptualization. 
\textbf{Xiongjun Zhang:} Writing – review \& editing,
Writing – original draft, Methodology, Investigation, Funding acquisition, Formal analysis, Data curation, Conceptualization. \\

\noindent\textbf{Declaration of competing interest}\\

The authors declare that they have no known competing financial interests or personal relationships that could have appeared to influence the work reported in this paper. \\

\noindent\textbf{Acknowledgments}\\

This research is supported partly by National Key  R\&D Program of China (2021YFA1000300, 2021YFA1000301), National Natural Science Foundation of China (12171189, 12021001, 92473208), Hubei Provincial Natural Science Foundation of China (2025AFB966), Fundamental Research Funds for the Central
Universities (XJ2026000601).   \\

\noindent\textbf{Data availability}\\

The data and code are publicly available at: \url{https://github.com/quanyumath/MTAH}.

\appendices
\section{Proof of Theorem \ref{thm:tucker_l20_rank_relaxed}}\label{Appendix:tucker_l20_rank_relaxed}
\begin{proof}
	For any Tucker representation $\mathcal{X}=\llbracket \mathcal{G};A,B,C\rrbracket$, the mode-$k$ unfoldings of $\mathcal{X}$ satisfy
	\[
	X_{(1)} = A\,G_{(1)}(C\otimes B)^\top,\quad
	X_{(2)} = B\,G_{(2)}(C\otimes A)^\top,\quad
	X_{(3)} = C\,G_{(3)}(B\otimes A)^\top.
	\]
	It then follows that
	\[
	\rank(X_{(1)})\le \rank(A)\le \|A\|_{2,0},
	\]
	where the second inequality holds because the rank of a matrix cannot exceed the number of its nonzero columns. By the same argument, we also have $\rank(X_{(2)})\le \|B\|_{2,0}$ and $\rank(X_{(3)})\le \|C\|_{2,0}$. Summing the above inequalities yields
	\[
	\sum_{k=1}^3 \rank(X_{(k)}) \le \|A\|_{2,0} + \|B\|_{2,0} + \|C\|_{2,0} .
	\]
	Since this inequality holds for any Tucker decomposition of $\mathcal{X}$, we further obtain
	\begin{equation}\label{Lower}
		\sum_{k=1}^3 \rank\!\bigl(X_{(k)}\bigr)
		\le
		\min_{\mathcal{X}=\llbracket \mathcal{G};A,B,C\rrbracket}
		\Bigl(\|A\|_{2,0}+\|B\|_{2,0}+\|C\|_{2,0}\Bigr).
	\end{equation}

	For each $k \in [3]$, let $s_k := \rank(X_{(k)})$ and choose a matrix $U_k \in \mathbb{R}^{n_k \times s_k}$ whose columns form an orthonormal basis for the column space of $X_{(k)}$. We construct a padded matrix $\tilde{U}_k \in \mathbb{R}^{n_k \times r_k}$ by appending $r_k - s_k$ zero columns to $U_k$, i.e., $\tilde{U}_k = [U_k, \mathbf{0}]$.
	
	Define the core tensor as
	\[
	\mathcal{G} = \mathcal{X} \times_1 \tilde{U}_1^\top \times_2 \tilde{U}_2^\top \times_3 \tilde{U}_3^\top.
	\]
	Observe that $\tilde{U}_k \tilde{U}_k^\top = U_k U_k^\top$. Since $U_k U_k^\top$ is the exact orthogonal projector onto the column space of $X_{(k)}$, we have $X_{(k)} = U_k U_k^\top X_{(k)} = \tilde{U}_k \tilde{U}_k^\top X_{(k)}$. 
	Thus, 
	\[
	\llbracket \mathcal{G}; \tilde{U}_1, \tilde{U}_2, \tilde{U}_3 \rrbracket = \mathcal{X} \times_1 (\tilde{U}_1 \tilde{U}_1^\top) \times_2 (\tilde{U}_2 \tilde{U}_2^\top) \times_3 (\tilde{U}_3 \tilde{U}_3^\top) = \mathcal{X},
	\]
	which confirms that $\mathcal{X} = \llbracket \mathcal{G}; \tilde{U}_1, \tilde{U}_2, \tilde{U}_3 \rrbracket$ is a valid decomposition.
	
	By construction, the non-zero columns of $\tilde{U}_k$ are exclusively the $s_k$ columns of $U_k$. Thus, $\|\tilde{U}_k\|_{2,0} = s_k = \rank(X_{(k)})$. Consequently, it follows that
	\begin{equation}\label{Upper}
		\min_{\mathcal{X}=\llbracket \mathcal{G};A,B,C\rrbracket} \Bigl(\|A\|_{2,0} + \|B\|_{2,0} + \|C\|_{2,0}\Bigr) \le \|\tilde{U}_1\|_{2,0} + \|\tilde{U}_2\|_{2,0} + \|\tilde{U}_3\|_{2,0} = \sum_{k=1}^3 \rank(X_{(k)}).
	\end{equation}
	Combining \eqref{Lower} and \eqref{Upper} yields the desired result, which completes the proof.
\end{proof}

\section{Proof of Theorem \ref{Thm:CA}}\label{Appendix:CA}
Before proving Theorem \ref{Thm:CA}, we present several auxiliary lemmas that will be used throughout the analysis.

\begin{lem}\label{Bound:Lag}
	The sequence $\{\Z_T^k\}_{k=1}^{\infty}$ generated by Algorithm~\ref{Alg:offline} is bounded.
\end{lem}
\begin{proof}
	By combining the first-order necessary optimality condition of \eqref{CP:S} with \eqref{SL:Lag}, we obtain
	\begin{equation}\label{eq:bound-Zk}
		0 \in \gamma\partial \|\mathcal{S}_T^{k+1}\|_q^q + \rho^k\big(\mathcal{S}_T^{k+1} - \mathcal{M}_T^{k+1} + \llbracket \G_T^{k+1}; A_T^{k+1},B_T^{k+1},C_T^{k+1} \rrbracket -\mathcal{Z}_T^k / \rho^k  \big) = \gamma\partial \|\mathcal{S}_T^{k+1}\|_q^q - \mathcal{Z}_T^{k+1}.
	\end{equation}
	For any $n\in[N]$, $t\in[T]$ and $p\in[P]$, it holds that
	$$
	\big\| \partial \|\mathcal{S}_T^{k+1}\|_q^q\big(n,t,p\big) \big\| = q \big|  \mathcal{S}_T^{k+1}\big(n,t,p\big) \big|^{q-1}.
	$$
	To avoid the numerical instability caused by the divergence of the above quantity as
	$\big| \mathcal{S}_T^{k+1}(n,t,p) \big| \to 0$, we introduce a small parameter
	$0<\epsilon\ll 1$ and use the approximation
	$$
	\big\| \partial \|\mathcal{S}_T^{k+1}\|_q^q\big(n,t,p\big) \big\| \approx \frac{q}{\max \left\{\epsilon^{1-q}, \big|  \mathcal{S}_T^{k+1}\big(n,t,p\big) \big|^{1-q}\right\}}.
	$$
	Thus, $ \big\| \partial \|\mathcal{S}_T^{k+1}\|_q^q\big(n,t,p\big) \big\| \le q/\epsilon^{1-q} $, which implies that $\partial \|\mathcal{S}_T^{k+1}\|_q^q$ is bounded. In view of \eqref{eq:bound-Zk}, we therefore conclude that $\mathcal{Z}_T^{k+1}$ is bounded.
\end{proof}

\begin{lem}\label{lem:decrease}
	Let $\hat{\Theta}_T^k := \{\Theta_T^k; \Z_T^k\} := \{\M_T^{k}, \G_T^{k}, A_T^{k}, B_T^{k}, C_T^{k}, \mathcal{S}_T^{k}, K_T^{k}; \mathcal{Z}_T^{k}\}$ denote the sequence generated by Algorithm \ref{Alg:offline}. Then, there exists a constant $\varpi > 0$ such that
	$$
	\mathscr{L}_{\rho^{k}}\big(\Theta_T^k; \Z_T^k\big) \ge \mathscr{L}_{\rho^{k}}\big(\Theta_T^{k+1}; \Z_T^k\big) + \frac{\varpi}{2}\big\|\Theta_T^{k+1} \setminus \{\mathcal{S}_T^{k+1}\} - \Theta_T^k \setminus \{\mathcal{S}_T^k\}\big\|^2,
	$$
	where $\Theta_T^k \setminus \{\mathcal{S}_T^k\}:= \{\M_T^{k}, \G_T^{k}, A_T^{k}, B_T^{k}, C_T^{k}, K_T^{k}\}$.
\end{lem}
\begin{proof}
	Utilizing the strong convexity of the $\M_T$-subproblem \eqref{CP:M} with modulus $\rho^k \ge \rho^0$, the optimality of $\M_T^{k+1}$ yields
	\begin{equation}\label{SC:M}
		\mathscr{L}_{\rho^{k}}\big(\M_T^{k}, \G_T^{k}, A_T^{k}, B_T^{k}, C_T^{k}, \mathcal{S}_T^{k}, K_T^{k}; \mathcal{Z}_T^{k}\big)\\
		\ge
		\mathscr{L}_{\rho^{k}}\big(\M_T^{k+1}, \G_T^{k}, A_T^{k}, B_T^{k}, C_T^{k}, \mathcal{S}_T^{k}, K_T^{k}; \mathcal{Z}_T^{k}\big)
		+\frac{\rho^0}{2}\big\|\M_T^{k+1}-\M_T^{k}\big\|^2.
	\end{equation}
	
	By the same argument, noting that $\G_T^{k+1}$ and $B_T^{k+1}$ are the unique minimizers of the strongly convex subproblems \eqref{CP:G} and \eqref{CP:B}, respectively, we derive the following sequence of inequalities.
	\begin{equation}\label{SC:G}
		\mathscr{L}_{\rho^{k}}\big(\M_T^{k+1}, \G_T^{k}, A_T^{k}, B_T^{k}, C_T^{k}, \mathcal{S}_T^{k}, K_T^{k}; \mathcal{Z}_T^{k}\big)\\
		\ge
		\mathscr{L}_{\rho^{k}}\big(\M_T^{k+1}, \G_T^{k+1}, A_T^{k}, B_T^{k}, C_T^{k}, \mathcal{S}_T^{k}, K_T^{k}; \mathcal{Z}_T^{k}\big)
		+\lambda_0\big\|\G_T^{k+1}-\G_T^{k}\big\|^2.
	\end{equation}
	\begin{equation}\label{SC:B}
		\mathscr{L}_{\rho^{k}}\big(\M_T^{k+1}, \G_T^{k+1}, A_T^{k+1}, B_T^{k}, C_T^{k}, \mathcal{S}_T^{k}, K_T^{k}; \mathcal{Z}_T^{k}\big)\\
		\ge
		\mathscr{L}_{\rho^{k}}\big(\M_T^{k+1}, \G_T^{k+1}, A_T^{k+1}, B_T^{k+1}, C_T^{k}, \mathcal{S}_T^{k}, K_T^{k}; \mathcal{Z}_T^{k}\big)
		+\lambda_2\big\|B_T^{k+1}-B_T^{k}\big\|^2.
	\end{equation}
	
	Since $\nabla \varphi_A$ is Lipschitz continuous with constant $\rho^k\|D_A^k\|_2^2$, the descent lemma yields that, for any $A_T$,
	\[
	\varphi_A\big(A_T\big)
	\le
	\varphi_A\big(A_T^k\big)
	+\big\langle \nabla\varphi_A(A_T^k),A_T-A_T^k\big\rangle
	+\frac{\rho^k\|D_A^k\|_2^2}{2}\big\|A_T-A_T^k\big\|^2.
	\]
	On the other hand, since $A_T^{k+1}$ is a minimizer of \eqref{CP:A_}, we have
	\[
	\lambda_1\big\|A_T^{k+1}\big\|_{2,q}^q
	+\big\langle \nabla\varphi_A(A_T^k),A_T^{k+1}-A_T^k\big\rangle
	+\frac{l_A^k}{2}\big\|A_T^{k+1}-A_T^k\big\|^2
	\le
	\lambda_1\big\|A_T^k\big\|_{2,q}^q.
	\]
	Combining the above two inequalities yields
	\begin{multline}\label{SC:A}
		\mathscr{L}_{\rho^k}\big(\M_T^{k+1},\G_T^{k+1},A_T^{k},B_T^k,C_T^k,\mS_T^k,K_T^k;\Z_T^k\big)
		\ge\\
		\mathscr{L}_{\rho^k}\big(\M_T^{k+1},\G_T^{k+1},A_T^{k+1},B_T^k,C_T^k,\mS_T^k,K_T^k;\Z_T^k\big)
		+\frac{l_A^k-\rho^k\|D_A^k\|_2^2}{2}\big\|A_T^{k+1}-A_T^k\big\|^2.
	\end{multline}
	
	By an analogous argument, the update of $C_T$ yields
	\begin{multline}\label{SC:C}
		\mathscr{L}_{\rho^k}\big(\M_T^{k+1},\G_T^{k+1},A_T^{k+1},B_T^{k+1},C_T^{k},\mS_T^k,K_T^k;\Z_T^k\big)
		\ge \\
		\mathscr{L}_{\rho^k}\big(\M_T^{k+1},\G_T^{k+1},A_T^{k+1},B_T^{k+1},C_T^{k+1},\mS_T^k,K_T^k;\Z_T^k\big)
		+\frac{l_C^k-\rho^k\|D_C^k\|_2^2}{2}\big\|C_T^{k+1}-C_T^k\big\|^2.
	\end{multline}
	
	Moreover, since $\mS_T^{k+1}$ is a minimizer of the subproblem \eqref{CP:S}, one has
	\begin{equation}\label{SC:S}
		\mathscr{L}_{\rho^k}\big(\M_T^{k+1},\G_T^{k+1},A_T^{k+1},B_T^{k+1},C_T^{k+1},\mS_T^{k},K_T^k;\Z_T^k\big)
		\ge 
		\mathscr{L}_{\rho^k}\big(\M_T^{k+1},\G_T^{k+1},A_T^{k+1},B_T^{k+1},C_T^{k+1},\mS_T^{k+1},K_T^k;\Z_T^k\big).
	\end{equation}
	
	Finally, with a properly chosen stepsize $\eta_K$, we obtain
	\begin{multline}\label{SC:K}
		\mathscr{L}_{\rho^k}\big(\M_T^{k+1},\G_T^{k+1},A_T^{k+1},B_T^{k+1},C_T^{k+1},\mS_T^{k+1},K_T^k;\Z_T^k\big)
		\ge \\
		\mathscr{L}_{\rho^k}\big(\M_T^{k+1},\G_T^{k+1},A_T^{k+1},B_T^{k+1},C_T^{k+1},\mS_T^{k+1},K_T^{k+1};\Z_T^k\big)
		+\frac{1}{2\eta_K}\big\|K_T^{k+1}-K_T^k\big\|^2.
	\end{multline}
	
	Summing inequalities \eqref{SC:M}--\eqref{SC:K} and defining $ \varpi:=\min\{\rho^0, 2\lambda_0, l_A^k-\rho^k\|D_A^k\|_2^2, 2\lambda_2, l_C^k-\rho^k\|D_C^k\|_2^2, 1/\eta_K\} $,
	we obtain the desired result.
\end{proof}

\begin{lem}\label{lem:bound}
	The sequence $\{\hat{\Theta}_T^k\}_{k=1}^{\infty}$ generated by Algorithm \ref{Alg:offline} is bounded.
\end{lem}
\begin{proof}
	According to the definition of $\mathscr{L}_{\rho^{k}}\big(\Theta_T^k; \Z_T^k\big)$, we have
	$$
	\mathscr{L}_{\rho^{k+1}}\big(\Theta_T^{k+1}; \mathcal{Z}_T^{k+1}\big) - \mathscr{L}_{\rho^{k}}\big(\Theta_T^{k+1}; \mathcal{Z}_T^k\big) 
	= \frac{\eta_{\rho} + 1}{2\rho^k} \big\| \mathcal{Z}_T^{k+1} - \mathcal{Z}_T^k \big\|^2.
	$$
	Combining this with Lemma \ref{lem:decrease} yields
	\begin{equation*}
		\begin{aligned}
			&\mathscr{L}_{\rho^{k+1}}\big(\Theta_T^{k+1}; \Z_T^{k+1}\big) - \mathscr{L}_{\rho^{k}}\big(\Theta_T^k; \Z_T^k\big)\\
			\le&\mathscr{L}_{\rho^{k+1}}\big(\Theta_T^{k+1}; \Z_T^{k+1}\big) - \mathscr{L}_{\rho^{k}}\big(\Theta_T^{k+1}; \Z_T^k\big) - \frac{\varpi}{2}\big\|\Theta_T^{k+1} \setminus \{\mathcal{S}_T^{k+1}\} - \Theta_T^k \setminus \{\mathcal{S}_T^k\}\big\|^2\\
			=& \frac{\eta_{\rho} + 1}{2\rho^k} \big\| \mathcal{Z}_T^{k+1} - \mathcal{Z}_T^k \big\|^2- \frac{\varpi}{2}\big\|\Theta_T^{k+1} \setminus \{\mathcal{S}_T^{k+1}\} - \Theta_T^k \setminus \{\mathcal{S}_T^k\}\big\|^2.
		\end{aligned}
	\end{equation*}
	By Lemma \ref{Bound:Lag}, the sequence of dual variables $\{\Z_T^k\}_{k=1}^{\infty}$ is bounded, which implies that their increments are uniformly bounded. Therefore, one can find a constant $\delta > 0$ such that $\sup_k \|\Z_T^{k+1} - \Z_T^k\|^2 \le \delta$. Summing the above inequality over $k=1, \dots, K$ yields
	\begin{equation}\label{bound:1}
		\begin{aligned}
			\mathscr{L}_{\rho^{K+1}}\big(\Theta_T^{K+1}; \Z_T^{K+1}\big) - \mathscr{L}_{\rho^{1}}\big(\Theta_T^1; \Z_T^1\big) + \frac{\varpi}{2}\sum_{k=1}^K\big\|\Theta_T^{k+1} \setminus \{\mathcal{S}_T^{k+1}\} - \Theta_T^k \setminus \{\mathcal{S}_T^k\}\big\|^2
			\le  \delta\sum_{k=1}^K\frac{\eta_{\rho} + 1}{2\rho^k} \le \frac{\eta_{\rho}\delta(\eta_{\rho}+1)}{2\rho^1(\eta_{\rho}-1)}.
		\end{aligned}
	\end{equation}
	This implies that $\mathscr{L}_{\rho^{K}}\big(\Theta_T^{K}; \Z_T^{K}\big)$ is upper bounded. From the definition of the augmented Lagrangian function, we have
	$$
	\begin{aligned}
		\infty &> \mathscr{L}_{\rho^{K}}\big(\Theta_T^{K}; \Z_T^{K}\big) + \frac{1}{2\rho^K}\big\|\mathcal{Z}_T^{K}\big\|^2 \\
		&= \Tr\big((B_T^K)^{\top}L(K_T^K)B_T^K\big) + \lambda_0\big\|\G_T^K\big\|^2 + \lambda_1\big\|A_T^K\big\|_{2,q}^q + \lambda_2\big\|B_T^K\big\|^2 + \lambda_3\big\|C_T^K\big\|_{2,q}^q + \gamma\big\|\mathcal{S}_T^K\big\|_q^q \\
		&\quad + \frac{\rho^K}{2}\big\| \mathcal{M}_T^K - \llbracket \G_T^K; A_T^K, B_T^K, C_T^K \rrbracket - \mathcal{S}_T^K + \mathcal{Z}_T^K/\rho^K \big\|^2.
	\end{aligned}
	$$
	Since all terms on the right-hand side are non-negative, the finite upper bound immediately implies that the sequences $\{\G_T^K\}$, $\{A_T^K\}$, $\{B_T^K\}$, $\{C_T^K\}$, and $\{\mathcal{S}_T^K\}$ are bounded. Furthermore, the boundedness of $\{B_T^K\}$ ensures that the pairwise distance matrix $E^K$ and the graph Laplacian terms are bounded. Considering the single-step gradient descent update rule for $K_T$ and the bounded nature of its gradient $\nabla \psi(K_T)$, the sequence $\{K_T^K\}$ inherently remains bounded given a proper initialization. Combined with the boundedness of the dual variables $\{\mathcal{Z}_T^K\}$, the finite upper bound on the final quadratic penalty term guarantees that $\{\mathcal{M}_T^K\}$ is also strictly bounded. Therefore, the entire generated sequence is uniformly bounded.
\end{proof}

\begin{lem}\label{lem:limit_diff}
	Suppose that $\{\Theta_T^k\}_{k=1}^{\infty}$ is the sequence of iterates generated by Algorithm \ref{Alg:offline}. Then, we have
	$$
	\lim_{k \to \infty} \big\|\Theta_T^{k+1} \setminus \{\mathcal{S}_T^{k+1}\} - \Theta_T^k \setminus \{\mathcal{S}_T^k\}\big\| = 0.
	$$
\end{lem}
\begin{proof}
	From the definition of the augmented Lagrangian, we have
	$$
	\mathscr{L}_{\rho^{k}}\big(\Theta_T^{k}; \Z_T^{k}\big) \ge - \frac{1}{2\rho^k}\big\|\mathcal{Z}_T^{k}\big\|^2.
	$$
	Since the sequence of dual variables $\{\mathcal{Z}_T^{k}\}$ is bounded and $\rho^k$ is bounded away from zero, $\mathscr{L}_{\rho^{k}}\big(\Theta_T^{k}; \Z_T^{k}\big)$ is bounded from below by some finite constant $\underline{\mathscr{L}}$. Taking the limit as $K \to \infty$ on both sides of the summed inequality \eqref{bound:1}, it follows that
	$$
	\frac{\varpi}{2}\sum_{k=1}^{\infty}\big\|\Theta_T^{k+1} \setminus \{\mathcal{S}_T^{k+1}\} - \Theta_T^k \setminus \{\mathcal{S}_T^k\}\big\|^2 \le \mathscr{L}_{\rho^{1}}\big(\Theta_T^1; \Z_T^1\big) - \underline{\mathscr{L}} + \frac{\eta_{\rho}\delta(\eta_{\rho}+1)}{2\rho^1(\eta_{\rho}-1)} < \infty.
	$$
	The fact that this infinite series of non-negative terms converges strictly implies that its general term must vanish asymptotically. Therefore, it holds that
	$$
	\lim_{k \to \infty} \big\|\Theta_T^{k+1} \setminus \{\mathcal{S}_T^{k+1}\} - \Theta_T^k \setminus \{\mathcal{S}_T^k\}\big\| = 0.
	$$
	This completes the proof.
\end{proof}

Now, we prove Theorem \ref{Thm:CA}.

\begin{proof}
	Given that the sequence $\{\hat{\Theta}_T^k\}_{k=1}^{\infty}$ is bounded as shown in Lemma \ref{lem:bound}, it follows from the Bolzano-Weierstrass theorem that there must exist an accumulation point $\hat{\Theta}_T^{\star}$ and a subsequence converging to it. For the sake of simplicity, we identify this convergent subsequence with the original sequence $\{\hat{\Theta}_T^k\}_{k=1}^{\infty}$.
	
	Based on the update rules for the dual variables, we have
	\begin{equation}\label{LS}
		\lim_{k\to\infty}\big\|\mathcal{M}_T^{k+1} - \llbracket \G_T^{k+1}; A_T^{k+1}, B_T^{k+1}, C_T^{k+1} \rrbracket - \mathcal{S}_T^{k+1}\big\| = \lim_{k\to\infty}\frac{1}{\rho^k}\big\|\mathcal{Z}_T^{k+1}-\mathcal{Z}_T^k\big\|=0.
	\end{equation}
	Consequently, 
	\begin{equation}\label{lfo:Lag}
		\mathcal{M}_T^\star = \llbracket \G_T^\star; A_T^\star, B_T^\star, C_T^\star \rrbracket + \mathcal{S}_T^\star,
	\end{equation}
	which indicates that the accumulation point satisfies the primal feasibility condition.
	
	According to \eqref{LS} and Lemma \ref{lem:limit_diff}, it holds that $\lim_{k\to\infty}\|\mS_T^{k+1}-\mS_T^k\| = 0$. Since Lemma \ref{lem:limit_diff} already establishes that the successive differences of the remaining variables vanish asymptotically, combining these results directly yields
	\begin{equation}\label{eq:limit_diff}
		\lim_{k\to\infty}\|\Theta_T^{k+1}-\Theta_T^k\| = 0.
	\end{equation}

	For the $\mathcal{M}_T$-subproblem, the first-order optimality condition yields
	\begin{equation}\label{fo:M}
		\mathscr{P}_{\Omega^c}\Big( \mathcal{Z}_T^k + \rho^k\big(\mathcal{M}_T^{k+1} - \llbracket \G_T^k; A_T^k, B_T^k, C_T^k \rrbracket - \mathcal{S}_T^k\big) \Big) = 0.
	\end{equation}
	By the dual update \eqref{SL:Lag} and the fact that $\|\Theta_T^{k+1}-\Theta_T^k\|\to 0$, passing to the limit in \eqref{fo:M} gives
	\begin{equation}\label{lfo:M}
		\mathscr{P}_{\Omega^c}\big(\mathcal{Z}_T^\star\big)=0.
	\end{equation}
	
	By analogous arguments, evaluating the first-order optimality conditions for the remaining subproblems and taking the limit as $k \to \infty$, the proximal or gradient error terms asymptotically vanish since $\|\Theta_T^{k+1}-\Theta_T^k\| \to 0$. Thus, we obtain the following stationary conditions:
	\begin{equation}\label{lfo:factors}
		\left\{
		\begin{aligned}
			&0 = 2\lambda_0 \G_T^\star - \mathcal{Z}_T^\star \times_1 (A_T^\star)^\top \times_2 (B_T^\star)^\top \times_3 (C_T^\star)^\top;\\
			&0 \in \lambda_1\partial\big(\|A_T^\star\|_{2,q}^q\big) - \mathcal{Z}_{T(1)}^\star \big(C_T^\star \otimes B_T^\star\big) \big(\G_{T(1)}^\star\big)^\top;\\
			&0 = 2L(K_T^\star)B_T^\star + 2\lambda_2 B_T^\star - \mathcal{Z}_{T(2)}^\star \big(C_T^\star \otimes A_T^\star\big) \big(\G_{T(2)}^\star\big)^\top;\\
			&0 \in \lambda_3\partial\big(\|C_T^\star\|_{2,q}^q\big) - \mathcal{Z}_{T(3)}^\star \big(B_T^\star \otimes A_T^\star\big) \big(\G_{T(3)}^\star\big)^\top;\\
			&0 \in \gamma\partial\big(\|\mathcal{S}_T^\star\|_q^q\big) - \mathcal{Z}_T^\star;\\
			&0 = \nabla_{K_T} \Tr\big((B_T^\star)^\top L(K_T^\star) B_T^\star\big).
		\end{aligned}
		\right.
	\end{equation}
	
	Combining the primal feasibility \eqref{lfo:Lag} with the optimality conditions \eqref{lfo:M} and \eqref{lfo:factors}, it is evident that the accumulation point $\hat{\Theta}_T^\star$ satisfies the KKT conditions. 
	
\end{proof}

\ifCLASSOPTIONcaptionsoff
  \newpage
\fi



%\bibliographystyle{IEEEtran}
\bibliographystyle{IEEEtran}
\bibliography{RefDE}



%\vfill


\end{document}